\documentclass[11pt,reqno]{amsart}
\usepackage[T1]{fontenc}
\usepackage{lmodern}
\usepackage[a4paper,margin=1in]{geometry}
\usepackage{amsmath,amssymb,amsthm,mathtools}
\usepackage{enumitem}
\usepackage{needspace}
\usepackage[expansion=false]{microtype}
\usepackage[colorlinks=true,linkcolor=blue,citecolor=blue,urlcolor=blue]{hyperref}
\hypersetup{pdftitle={Multiplier interpolation preservers and their boundary traces},pdfauthor={Jian Wu}}
\numberwithin{equation}{section}
\newtheorem{theorem}{Theorem}[section]
\newtheorem{lemma}[theorem]{Lemma}
\newtheorem{proposition}[theorem]{Proposition}
\newtheorem{corollary}[theorem]{Corollary}
\theoremstyle{definition}

\newtheorem{example}[theorem]{Example}

\newcommand{\HH}{\mathcal H}
\newcommand{\Mult}{\operatorname{Mult}}
\newcommand{\Rea}{\operatorname{Re}}
\newcommand{\EE}{\mathcal E}
\newcommand{\D}{\mathbb D}
\newcommand{\N}{\mathbb N}
\newcommand{\C}{\mathbb C}
\newcommand{\R}{\mathbb R}

\newcommand{\ip}[2]{\langle #1,#2\rangle}

\setlist[enumerate,1]{label=\textup{(\roman*)},leftmargin=*,itemsep=3pt}
\title[Multiplier interpolation preservers]{Multiplier interpolation preservers and their boundary traces}
\author{Jian Wu}
\date{}
\makeatletter
\@ifundefined{subjclassname@2020}{%
  \@namedef{subjclassname@2020}{\textup{2020} Mathematics Subject Classification}%
}{}
\makeatother
\begin{document}

\begin{abstract}
We study the geometry and boundary traces of maps that preserve
multiplier interpolation in both directions.
When separation and the Bessel property of normalized kernel vectors
characterize interpolation, we obtain a geometric criterion in terms of
kernel distances and two-sided norm estimates for weighted sums of kernel
projections. The key step is to show that qualitative preservation of
Bessel families of unit vectors implies a uniform one-sided norm estimate
for nonnegative linear combinations of the corresponding rank-one
orthogonal projections.
We construct a family of complete Pick kernels on the disk and determine
when the radial extensions of all maps in
$H\subseteq\operatorname{Homeo}(\partial\mathbb D)$ preserve interpolation
for a single kernel in the family. This holds exactly when $H$ is contained
in a $\sigma$-compact subset of the group in the uniform topology.
Let $K(z,w)=\sum_{n=0}^{\infty}a_n\langle z,w\rangle^n$ be a unitarily invariant kernel on a complex ball of finite dimension, with $a_0=1$ and $a_n>0$ for $n\ge1$. If $a_n\asymp(n+1)^{\alpha-1}$ for some $\alpha>0$, then every interpolation preserver is a quasiisometry of the complex hyperbolic ball. If $K$ has the complete Pick property, then $\sum_{n=0}^{\infty}a_n=\infty$ if and only if every bijective interpolation preserver has a homeomorphic boundary trace.
Strong quasisymmetry characterizes the boundary traces in the Hardy space,
and a logarithmic three-point condition characterizes them in the
Dirichlet space. For the disk power kernels
$K_\alpha(z,w)=(1-z\bar w)^{-\alpha}$ with $0<\alpha<1$, a two-sided
Riesz energy estimate characterizes the traces among strongly
quasisymmetric maps. The preserver and trace classes increase strictly
with $\alpha$ on $(0,1]$ and are constant for $\alpha\ge1$.
For the Drury--Arveson space on $\mathbb B_d$, $2\le d<\infty$, a
boundary energy estimate characterizes the traces among sphere
homeomorphisms quasisymmetric in the Kor\'anyi distance.
In each classical setting, once a homeomorphic preserver $S_h$ with
trace $h$ is fixed, every preserver with that trace factors uniquely as
$\Psi\circ S_h$, where $\Psi$ is a preserver with identity trace.
\end{abstract}

\maketitle
\raggedbottom

\section{Introduction}
A reproducing kernel determines which families of points admit multiplier interpolation.
What geometric information can be recovered from these families? We study this question through maps that preserve multiplier interpolation in both directions.

Let $K$ be a reproducing kernel on $X$, and let $\HH(K)$ denote the associated reproducing kernel Hilbert space.
An indexed family $\Lambda=(x_j)_{j\in J}$ in $X$, with $J$ finite or countable, is \emph{multiplier interpolating} if for each $w\in\ell^\infty(J)$ there is a multiplier $\varphi$ of $\HH(K)$ such that $\varphi(x_j)=w_j$ for all $j\in J$.
Given another reproducing kernel $L$ on $Y$, we call $\Phi:X\to Y$ an \emph{interpolation preserver} if, for every such family $\Lambda$, $\Lambda$ is multiplier interpolating for $K$ exactly when $(\Phi(x_j))_{j\in J}$ is multiplier interpolating for $L$. We use indexed families because distinct nodes may have the same image under \(\Phi\).

We seek a geometric characterization of these maps in terms of the normalized kernel vectors of $K$ and $L$.
For kernels on the disk or the ball, we also ask how preservation of multiplier interpolation constrains the boundary behavior of $\Phi$.
Conversely, given a boundary homeomorphism $h$, when does an interpolation preserver with trace $h$ exist, and how much freedom is there in choosing it? For several classical spaces, the necessary conditions we obtain on boundary traces are also sufficient for realization.
A unique factorization theorem then describes all preservers with a given trace.
\subsection{A geometric criterion for interpolation preservers}

We begin in Section~\ref{sec:arbitrary} with multiplier interpolation for an arbitrary reproducing kernel.
We express the interpolation constant of an indexed family in terms of the point evaluations at its nodes and give an upper bound for the constant after small perturbations of the nodes.

Theorem~\ref{thm:automatic} applies to any two families of unit vectors with a common index set.
It shows that qualitative preservation of the Bessel property implies a uniform one-sided operator norm estimate for finite nonnegative linear combinations of the orthogonal projections
onto the lines spanned by these vectors.
The proof uses the partition theorem of Marcus, Spielman, and Srivastava~\cite[Corollary~1.5]{MSS} in the form stated for Bessel sequences in \cite[Theorem~6.1]{BCMS}.
Applying Theorem~\ref{thm:automatic} to the normalized kernel vectors of $K$ and $L$ is a key step in the proof of the geometric criterion.

Suppose that for each of the kernels $K$ and $L$, separation and the Bessel property of the normalized kernel vectors characterize
interpolation.
Our first main result, Theorem~\ref{thm:sc}, then gives a geometric criterion for $\Phi:X\to Y$ to preserve multiplier
interpolation in both directions.
The criterion combines conditions on the distances between the lines spanned by kernel vectors with a uniform two-sided comparison of the norms of finite nonnegative linear
combinations of the orthogonal projections onto those lines.
Example~\ref{ex:sc-distance} shows that a map can distort all kernel distances by a factor arbitrarily close to one and still send an interpolating family to a family that is not interpolating.

\subsection{Recovery and realization of boundary traces}

For a kernel on the unit disk or on a finite-dimensional complex unit ball, let $\Phi$ be an interpolation preserver from the domain to itself.
We call a map $h$ from the boundary to itself the \emph{boundary trace} of $\Phi$, and write $h=\partial\Phi$, if for each boundary point $\xi$ we have $\Phi(z_n)\to h(\xi)$ along every sequence $z_n\to\xi$.

For a disk kernel whose multipliers are continuous and separate points, Theorem~\ref{general:escape} characterizes when every interpolation preserver $\Phi$ satisfies
$|z_n|\to1 \Longleftrightarrow |\Phi(z_n)|\to1$
for every sequence $(z_n)$ in the disk. This holds if and only if
every sequence $(z_n)$ with $|z_n|\to1$ has a multiplier interpolating subsequence.
For a continuous irreducible complete Pick kernel normalized at a point of $\D$, these conditions are equivalent to
$K(z,z)\to\infty$ as $|z|\to1$ (Corollary~\ref{cor:disk-escape-diagonal}).
To show that the images of all sequences converging to the
same boundary point have a common limit, we also use the condition on kernel distances in Theorem~\ref{thm:sc}\textup{(iii)}.

Under the hypotheses of Theorem~\ref{inv:ray}, every preserver has a homeomorphic boundary trace. The asymptotic change in radial depth is determined by how the trace changes distances between nearby boundary points.
We use this relation to study which families of circle homeomorphisms can be realized by radial extensions for a common disk kernel.
Theorem~\ref{inv:main} constructs a family of complete Pick
kernels $K_e$ on the disk with the following property.
For a set $H$ of circle homeomorphisms, the radial extensions of all $h\in H$ preserve interpolation for a common $K_e$ if and only if $H$ is contained in a $\sigma$-compact subset of the circle homeomorphism group equipped with the topology of uniform convergence.
The trace sets of these kernels cover the entire group, and no
countable subfamily does so (Corollary~\ref{inv:size}).

We next fix the kernel and ask when an interpolation preserver must have a homeomorphic boundary trace.
Consider a unitarily invariant kernel $K(z,w)=\sum_{n\ge0}a_n\ip{z}{w}^n$ on a finite-dimensional complex unit ball, with $a_0=1$ and $a_n>0$. If $K$ is complete Pick, the coefficient sum diverges if and only if every bijective preserver has a homeomorphic boundary trace (Theorem~\ref{ball:bijective-cp}).
Theorem~\ref{ball:coefficients} treats all preservers without the
complete Pick assumption in two cases.
If $a_n\asymp(n+1)^{\alpha-1}$ for some $\alpha>0$, the coefficient sum diverges and every preserver is a quasiisometry of the complex hyperbolic ball, hence has a homeomorphic boundary trace.
If the coefficients are nonincreasing, $\sup_{n\ge1}na_n<\infty$, and separation and the Bessel property of the normalized kernel vectors characterize interpolation, the coefficient sum diverges if and only if every preserver has a homeomorphic boundary trace.

\subsection{Boundary traces in classical spaces}
For the power kernels $K_\alpha(z,w)=(1-z\bar w)^{-\alpha}$ on the disk, $\alpha>0$, write $\mathcal P_\alpha$ for the class of
interpolation preservers and $\mathcal B_\alpha$ for the set of their boundary traces.
In the Hardy case $\alpha=1$, the traces are precisely the strongly quasisymmetric circle homeomorphisms (Theorem~\ref{thm:hardy}).
For $0<\alpha<1$, a circle homeomorphism belongs to $\mathcal B_\alpha$ if and only if it is strongly quasisymmetric and satisfies the two-sided Riesz energy estimate in Theorem~\ref{disk:power-functions}.
The preserver classes and the boundary trace classes both increase strictly with $\alpha$ on $(0,1]$ and are constant for $\alpha\ge1$.

\Needspace{3\baselineskip}
More precisely, for $0<a<b<1\le t$, Theorem~\ref{disk:plateau} gives
\mbox{$\mathcal P_a\subsetneq\mathcal P_b\subsetneq\mathcal P_1=\mathcal P_t$}
and \mbox{$\mathcal B_a\subsetneq\mathcal B_b\subsetneq\mathcal B_1=\mathcal B_t$}.
To prove strictness for $0<a<b<1$, we construct a strongly
quasisymmetric circle homeomorphism that raises the Hausdorff dimension of a regular Cantor set from below $a$ to a value between $a$ and $b$.
This map satisfies the two-sided Riesz energy estimate for $b$ and fails it for $a$ (Theorem~\ref{disk:power-strict}).

For the Dirichlet space, the logarithmic three-point condition
characterizes the boundary traces of interpolation preservers
(Theorem~\ref{disk:dirichlet}).
The trace class strictly contains the class of quasisymmetric circle homeomorphisms and is strictly contained in the class of bi-H\"older circle homeomorphisms (Theorem~\ref{disk:plateau}). For the Drury--Arveson space on $\mathbb B_d$, $2\le d<\infty$, a sphere homeomorphism occurs as a trace if and only if it is quasisymmetric with respect to the Kor\'anyi distance and satisfies a uniform two-sided energy estimate for every finite list of boundary points and every choice of scales and nonnegative weights (Theorem~\ref{ball:sphere}).

In each of these spaces, we also describe all preservers with a given trace.
Once a homeomorphic preserver $S_h$ with trace $h$ is fixed,
every preserver $\Phi$ with that trace factors uniquely as
$\Phi=\Psi\circ S_h$, where $\Psi$ is a preserver with $\partial\Psi=\mathrm{id}$
(Theorem~\ref{classical:factorization}).
The hyperbolic displacement of $\Psi$ depends on the space.
Every Hardy preserver with identity trace has bounded hyperbolic
displacement. The example following Theorem~\ref{disk:dirichlet}
gives a homeomorphic Dirichlet preserver with identity trace whose hyperbolic displacement tends to infinity as $|z|\to1$.

\subsection{Relation to earlier work}
Carleson's theorem~\cite{Carleson,Garnett} characterizes interpolating sequences for $H^\infty(\D)$ by separation and a Carleson measure condition. Aleman, Hartz, McCarthy and Richter~\cite{AHMR} extended this characterization to multiplier interpolation for irreducible complete Pick kernels.
In our formulation \textup{(SC)}, the Carleson measure condition is expressed equivalently as the Bessel property of the normalized kernel vectors.
For any two kernels $K$ and $L$ satisfying \textup{(SC)}, Theorem~\ref{thm:sc} gives a geometric criterion for a map $\Phi:X\to Y$ to preserve multiplier interpolation in both directions.

Arcozzi, Rochberg and Sawyer~\cite[Proposition~27]{ARSDA}
characterized Carleson measures for the Drury--Arveson space by a
bilinear inequality involving the real part of its reproducing kernel.
Using the representation of Agler and McCarthy~\cite{AM}, we show
that for normalized irreducible complete Pick kernels $K$ and $L$, the weighted projection comparison in Theorem~\ref{thm:sc} is equivalent to a uniform comparison of the energies of a finite family of nodes and its image under $\Phi$
(Proposition~\ref{prop:energy}). We use this equivalence to obtain boundary energy criteria for the power kernels $K_\alpha$,
$0<\alpha<1$, on the disk and for the Drury--Arveson kernel on the ball.

For quasiconformal self-maps of the upper half-plane, Astala and
Zinsmeister~\cite{AZ} showed that a map with a strongly quasisymmetric boundary map sends every interpolating sequence to an interpolating sequence.
Gonz\'alez and Nicolau~\cite{GN} proved the converse.
Our earlier work treated continuous maps of the disk~\cite{WuContinuous} and, in the setting of diagonal operator orbits, interpolation preservers satisfying the additional estimate $1-|\Phi(z)|^2\asymp 1-|z|^2$~\cite{WuOrbit}.
Theorem~\ref{thm:hardy} treats arbitrary maps $\Phi:\D\to\D$.
If $\Phi$ preserves Hardy multiplier interpolation in both directions, then it has a strongly quasisymmetric boundary trace and lies at bounded hyperbolic distance from a quasiconformal disk homeomorphism with the same trace.

Section~\ref{sec:arbitrary} treats multiplier interpolation for an arbitrary kernel.
Section~\ref{sec:sc} derives a uniform norm estimate from preservation of the Bessel property and uses it to prove the
geometric criterion for interpolation preservers under \textup{(SC)}.
Section~\ref{sec:radial} studies boundary recovery on the ball and determines when the radial extensions of a family of circle
homeomorphisms preserve interpolation for a common disk kernel $K_e$.
Section~\ref{disk:classical-disk} characterizes the boundary traces in the classical spaces and describes all preservers with a given trace.

We write $A\lesssim B$ if $A\le CB$ for some constant $C>0$
independent of the variables under consideration, and $A\asymp B$
if both $A\lesssim B$ and $B\lesssim A$. We write $A\sim B$ if
$A/B\to1$ in the stated limit.

\section{Multiplier interpolation for an arbitrary kernel}\label{sec:arbitrary}

Let \(K\) be a reproducing kernel on \(X\) with \(K(x,x)>0\).
In \(A=\Mult(\HH(K))\) the norm is \(\|\varphi\|_A=\|M_\varphi\|\),
where \(M_\varphi f=\varphi f\) is the bounded multiplication operator.
For a finite or countable family \(\Lambda=(x_j)_{j\in J}\), put
\(R_\Lambda\varphi=(\varphi(x_j))_{j\in J}\). Interpolation means
\(R_\Lambda A=\ell^\infty(J)\), so it depends only on \(A\) as a set of functions.
Put \(I_K(\Lambda)=\sup_{\|w\|_\infty\le1}\inf_{R_\Lambda\varphi=w}\|\varphi\|_A\),
with \(\inf\varnothing=\infty\), \(I_K(\varnothing)=0\), \(1/0=\infty\)
and \(1/\infty=0\).

The weak operator closed algebra \(A\) has predual \(A_*\) consisting of the
functionals \(\varphi\mapsto\operatorname{tr}(M_\varphi Q)\) for trace-class
\(Q\) on \(\HH(K)\), with the quotient of the trace norm \(\|\cdot\|_1\). Write \(K_x=K(\cdot,x)\),
\(u_x=K_x/\sqrt{K(x,x)}\), and let \(P_{u_x}\) be the orthogonal projection
onto \(\C u_x\). Since the point evaluation satisfies
\(\delta_x(\varphi)=\varphi(x)=\langle M_\varphi u_x,u_x\rangle\),
\(P_{u_x}\) represents \(\delta_x\). For \(\delta_A(x,y)=\|\delta_x-\delta_y\|_{A_*}\)
and \(d_K(x,y)=(1-|\langle u_x,u_y\rangle|^2)^{1/2}\), it follows that
\(\delta_A(x,y)\le\|P_{u_x}-P_{u_y}\|_1=2d_K(x,y)\), the equality being
computed on the span of \(u_x,u_y\).

\begin{proposition}\label{general:dual}\label{general:perturb}
Let \(T_\Lambda:\ell^1(J)\to A_*\) be given by \(T_\Lambda a=\sum_j a_j\delta_{x_j}\).
Then \(I_K(\Lambda)^{-1}=\inf_{\|a\|_1=1}\|T_\Lambda a\|_{A_*}\).
In particular, \(\Lambda\) is interpolating if and only if \(T_\Lambda\) is
bounded below. If \(0<C=I_K(\Lambda)<\infty\) and \(\Gamma=(y_j)_{j\in J}\)
satisfies \(\varepsilon=\sup_j\delta_A(x_j,y_j)<1/C\), then
\(I_K(\Gamma)\le C/(1-C\varepsilon)\).
\end{proposition}
\begin{proof}
Since \(T_\Lambda^*=R_\Lambda\), Hahn--Banach gives an interpolant of
norm at most \(M>0\) for \(w\in\ell^\infty(J)\) exactly when
\(\big|\sum_j a_jw_j\big|\le M\|T_\Lambda a\|_{A_*}\) for every
\(a\in\ell^1(J)\). Taking the supremum over \(\|w\|_\infty\le1\) gives
the formula, and the open mapping theorem gives the equivalence.
Since \(\|T_\Gamma-T_\Lambda\|\le\varepsilon\), we have
\(\|T_\Gamma a\|_{A_*}\ge(C^{-1}-\varepsilon)\|a\|_1\), as required.
\end{proof}

Let \(\mathcal J_A\) consist of the subsets of \(X\) containing no infinite
interpolating subset. Since interpolation passes to subsets, \(\mathcal J_A\)
is closed under subsets and finite unions.

\begin{proposition}\label{general:exchange}
Suppose \(\Phi:X\to X\) satisfies
\(\delta_x=\delta_y\Longleftrightarrow\delta_{\Phi(x)}=\delta_{\Phi(y)}\)
for all \(x,y\in X\). If \(E_\varepsilon=\{x\in X:\delta_A(x,\Phi(x))\ge
\varepsilon\}\) and \(\Phi(E_\varepsilon)\) belong to \(\mathcal J_A\)
for every \(\varepsilon>0\), then \(\Phi\) preserves interpolation in both
directions.
\end{proposition}
\begin{proof}
First consider adjoining one point \(x\) to an interpolating family
\(\Lambda=(x_j)_{j\in J}\) with \(\delta_x\ne\delta_{x_j}\) for all \(j\).
For \(\Lambda=\varnothing\), constant multipliers suffice. By Proposition~\ref{general:dual},
\(T_\Lambda\) has closed range. If \(\delta_x\) vanishes on \(\ker R_\Lambda\),
then \(R_\Lambda=T_\Lambda^*\) and Hahn--Banach give \(\delta_x=T_\Lambda a\)
for some \(a\in\ell^1(J)\). Put \(\chi(w)=\sum_j a_jw_j\). Since
\(\chi\circ R_\Lambda=\delta_x\) and \(R_\Lambda\) is onto, \(\chi\)
is multiplicative and unital on \(\ell^\infty(J)\). Its values on the
coordinate vectors satisfy \(a_j^2=a_j\), and \(\sum_j a_j=\chi(1)=1\).
This forces \(\delta_x=\delta_{x_j}\) for some \(j\).
Thus some \(g\in\ker R_\Lambda\) has \(g(x)=1\). Adding a scalar multiple
of \(g\) to an interpolant prescribes its value at \(x\).

Now consider \(\Lambda=(x_j)_{j\in J}\) and \(\Gamma=(\Phi(x_j))_{j\in J}\).
Suppose one is nonempty and interpolating with constant \(C\), and set
\(\varepsilon=1/(2C)\). Only finitely many indices have \(x_j\in E_\varepsilon\),
since both \(E_\varepsilon\) and \(\Phi(E_\varepsilon)\) belong to \(\mathcal J_A\).
On the remaining indices, if any, the constant is at most \(C\), so
Proposition~\ref{general:perturb} gives interpolation on the other side.
The interpolating family has distinct evaluations, hence so does the other
family by hypothesis. We may therefore adjoin the omitted nodes one at a time.
\end{proof}

If \(A\) separates points, that is, \(\delta_x\ne\delta_y\) for \(x\ne y\),
an affine change of a separating multiplier interpolates any data on two
distinct nodes. Hence every interpolation preserver is injective. Now let \(X=\D\) and suppose \(A\subset C(\D)\)
separates points. Call \((z_n)\) escaping if \(|z_n|\to1\). Every infinite
interpolating sequence escapes, since no continuous multiplier takes the
values \(0\) and \(1\) alternately on a subsequence converging in \(\D\).

\Needspace{5\baselineskip}
\begin{theorem}\label{general:escape}
The following assertions are equivalent.
\begin{enumerate}
\item Every escaping sequence has an interpolating subsequence.
\item The members of \(\mathcal J_A\) are exactly the relatively compact subsets of \(\D\).
\item For every interpolation preserver \(\Phi:\D\to\D\) and every sequence
\((z_n)\) in \(\D\), \((z_n)\) escapes if and only if \((\Phi(z_n))\) escapes.
\item The equivalence in \textup{(iii)} holds for every bijective interpolation preserver.
\end{enumerate}
\end{theorem}
\begin{proof}
Every relatively compact set belongs to \(\mathcal J_A\), and every other
set contains an escaping sequence. Thus \textup{(i)} implies \textup{(ii)}.
Conversely, apply \textup{(ii)} to the range of an escaping sequence.
If \textup{(iii)} fails, one of the two sequences converges in \(\D\)
along a subsequence on which the other escapes. Under \textup{(i)} the
escaping subsequence has an interpolating subsequence. Two-sided preservation
then gives an interpolating subsequence converging in \(\D\), a contradiction.
Thus \textup{(i)} implies \textup{(iii)}, which implies \textup{(iv)}.

If \textup{(i)} fails, choose distinct \(z_n\) escaping with
\(\{z_n:n\ge1\}\in\mathcal J_A\), and distinct \(w_n\to0\) outside this set.
Their union \(S=\{z_n,w_n:n\ge1\}\) belongs to \(\mathcal J_A\).
Let \(\Phi\) exchange \(z_n\) with \(w_n\) and fix all other points.
It is bijective, \(A\) separates points, and \(E_\varepsilon,\Phi(E_\varepsilon)
\subset S\) for every \(\varepsilon>0\). Proposition~\ref{general:exchange}
gives a preserver violating \textup{(iv)}.
\end{proof}

A kernel has the complete Pick property if, for any distinct nodes
\(x_1,\ldots,x_n\) and matrices \(W_1,\ldots,W_n\in M_m(\C)\) of any
size \(m\ge1\), positivity of \([K(x_i,x_j)(I_m-W_iW_j^*)]_{i,j=1}^n\)
implies the existence of a contractive matrix-valued multiplier taking
\(x_i\) to \(W_i\) for every \(i\). Here \(I_m\) is the identity matrix.
The kernel is irreducible if \(K(x,y)\ne0\) for all \(x,y\) and \(K_x,K_y\)
are linearly independent for \(x\ne y\). It is normalized at \(o\) if \(K_o=1\).

\begin{corollary}\label{cor:disk-escape-diagonal}
Let \(K\) be a continuous irreducible complete Pick kernel on \(\D\)
normalized at \(o\in\D\). Each condition in Theorem~\ref{general:escape}
is equivalent to \(K(z,z)\to\infty\) as \(|z|\to1\). In particular, the
diagonal diverges at the boundary if every bijective interpolation preserver
has a boundary trace.
\end{corollary}
\begin{proof}
Since \(1=K_o\) and \(K\) is continuous, every multiplier
\(\varphi=M_\varphi 1\) belongs to \(\HH(K)\subset C(\D)\).
Irreducibility and two-point Pick interpolation give point separation.
If the diagonal diverges, then \(\|K_{z_n}\|^2=K(z_n,z_n)\to\infty\)
along every escaping sequence, so \cite[Proposition~5.1]{AHMR} gives
\textup{(i)} of Theorem~\ref{general:escape}.

Conversely, let \(\Lambda=(z_j)\) be interpolating, fix \(C>I_K(\Lambda)\),
and put \(u_j=u_{z_j}\). For each choice of signs \(\varepsilon_j=\pm1\),
take \(\varphi\in A\) with \(\varphi(z_j)=\varepsilon_j\) and
\(\|M_\varphi\|\le C\). Since \(M_\varphi^*(\varepsilon_j u_j)=u_j\),
we have \(\|\sum_j a_j u_j\|\le C\|\sum_j\varepsilon_j a_j u_j\|\)
for every finitely supported scalar family \((a_j)\). Squaring and
averaging over the signs on its support gives
\(\|\sum_j a_j u_j\|^2\le C^2\sum_j|a_j|^2\).
By \(\ell^2\) duality, \(\sum_j|\langle f,u_j\rangle|^2\le C^2\|f\|^2\)
for \(f\in\HH(K)\). Taking \(f=1=K_o\) gives
\(\sum_j K(z_j,z_j)^{-1}\le C^2\). Thus an escaping sequence with bounded
diagonal has no interpolating subsequence.

By compactness of \(\partial\D\), a map with a circle-valued boundary
trace sends escaping sequences to escaping sequences. Applying this to
each bijective preserver and its inverse gives \textup{(iv)} of the theorem.
\end{proof}

\section{Interpolation preservers and normalized kernel vectors}\label{sec:sc}

Suppose that separation and a Carleson measure condition characterize
multiplier interpolation for each of two kernels. For either kernel,
any family of nodes whose normalized kernel vectors form a Bessel
family splits into finitely many interpolating subfamilies. It follows
that a map preserving multiplier interpolation also preserves the Bessel
property of the normalized kernel vectors. To prove
Theorem~\ref{thm:sc}, we first show that this implication yields a
uniform norm estimate for finite sums of rank-one orthogonal
projections with nonnegative weights.

\subsection{Uniform bounds from preservation of the Bessel property}

We write $\N=\{1,2,\ldots\}$. Indexed families may contain repetitions.
We use the Gram matrix convention $G_{ij}=\ip{u_j}{u_i}$. For a unit
vector $u$, let $P_u$ denote the orthogonal projection onto $\C u$.
A family $(u_j)_{j\in J}$ in a Hilbert space $H$ is Bessel with bound
$B$ if $\sum_{j\in J}|\ip{f}{u_j}|^2\le B\|f\|^2$ for every $f\in H$.
The optimal Bessel bound of a finite family of unit vectors
$(u_j)_{j\in J}$ is $\|\sum_{j\in J}P_{u_j}\|$.
A family $(u_j)_{j\in J}$ is a Riesz sequence with bounds
$0<A\le B<\infty$ if
$A\sum_j|c_j|^2\le\|\sum_jc_ju_j\|^2\le B\sum_j|c_j|^2$
for every finitely supported scalar family $(c_j)_{j\in J}$.

\begin{theorem}\label{thm:automatic}
Let $(u_x)_{x\in X}$ and $(v_x)_{x\in X}$ be families of unit vectors
in Hilbert spaces $H_0$ and $H_1$, respectively. The following
conditions are equivalent.
\begin{enumerate}
\item For every finite or countable indexed family $(x_j)_{j\in J}$
in $X$, if $(u_{x_j})_{j\in J}$ is Bessel, then so is
$(v_{x_j})_{j\in J}$.

\item There is a constant $C<\infty$ such that
$\bigl\|\sum_{j=1}^N a_jP_{v_{x_j}}\bigr\|
 \le C\bigl\|\sum_{j=1}^N a_jP_{u_{x_j}}\bigr\|$
for every $N\in\N$, all $x_1,\ldots,x_N\in X$, and all
$a_1,\ldots,a_N\ge0$.
\end{enumerate}
\end{theorem}

\begin{proof}
Assume \textup{(i)}. We claim that there is a constant $M<\infty$
such that, for every finite indexed family $(x_j)_{j\in J}$, if
$(u_{x_j})_{j\in J}$ has Bessel bound $4$, then $(v_{x_j})_{j\in J}$
has Bessel bound $M$. Suppose otherwise. We construct finite blocks
$F_n$ inductively. At step $n$, let $E_n$ be the span of the vectors
$u_{x_j}$ from the preceding blocks, with $E_1=\{0\}$, and let $P_n$
be the orthogonal projection onto $E_n$.

Choose an integer $m>4^{n+1}\operatorname{rank}P_n$. Since the claim
fails, there is a finite indexed family $(x_j)_{j\in J}$ such that
$(u_{x_j})_{j\in J}$ has Bessel bound $4$ and
$\sum_{j\in J}|\ip{g_n}{v_{x_j}}|^2\ge m(n+1)$ for some unit vector
$g_n\in H_1$. Write $u_j=u_{x_j}$ and $v_j=v_{x_j}$. Since each
summand is at most $1$, we can select $m$ disjoint blocks in
succession, stopping each block as soon as its sum reaches $n$.
The sum on each block then lies in $[n,n+1)$. Applying the Bessel
inequality for $(u_j)_{j\in J}$ to an orthonormal basis of $E_n$
and summing gives
$\sum_{j\in J}\|P_nu_j\|^2\le4\operatorname{rank}P_n$.
Averaging over the $m$ blocks gives a block $F_n$ for which
\[
 \sum_{j\in F_n}\|P_nu_j\|^2\le4^{-n},
 \qquad
 \sum_{j\in F_n}|\ip{g_n}{v_j}|^2\ge n.
\]

Let $W_n=E_{n+1}\ominus E_n$ and let $P_{W_n}$ be the orthogonal
projection onto $W_n$. For $j\in F_n$, we have
$u_j=P_nu_j+P_{W_n}u_j$. Since the vectors $u_j$ in each block
have Bessel bound $4$, the preceding estimates give
\[
 \sum_{j\in F_n}|\ip{f}{u_j}|^2
 \le 8\|P_{W_n}f\|^2+2\cdot4^{-n}\|f\|^2
 \qquad (f\in H_0).
\]
The subspaces $W_n$ are mutually orthogonal, so summing over $n$
shows that the concatenation of the families $(u_j)_{j\in F_n}$ is
Bessel. On the other hand, $\sum_{j\in F_n}|\ip{g_n}{v_j}|^2\ge n$
for every $n$, so the concatenation of the families $(v_j)_{j\in F_n}$
has no finite Bessel bound. This contradicts \textup{(i)} and proves
the claim.

Now let $B\ge1$ be the optimal Bessel bound of a nonempty finite
family $(u_{x_j})_{j\in J}$ and put $r=\lceil B\rceil$. Applying
\cite[Theorem~6.1]{BCMS} to the vectors $u_{x_j}/\sqrt B$ and
scaling back gives a partition into at most $r$ subfamilies, each
with Bessel bound $(1+\sqrt{B/r})^2\le4$. By the claim, each
corresponding subfamily of $(v_{x_j})_{j\in J}$ has Bessel bound
$M$. Thus the full family has Bessel bound $rM\le2MB$, proving
\textup{(ii)} for unit weights. For nonnegative rational weights
$a_j=m_j/q$, repeat each $x_j$ exactly $m_j$ times and divide by $q$.
Continuity gives the estimate for all nonnegative weights.

Conversely, if $(u_{x_j})_{j\in J}$ has Bessel bound $B$, then
\textup{(ii)} with unit weights gives the bound $CB$ for every
finite subfamily of $(v_{x_j})_{j\in J}$, and hence for the full
family.
\end{proof}

The next lemma selects a Riesz sequence while keeping both vectors
in each selected pair.

\begin{lemma}\label{lem:pairs}
Let $(a_n)_{n\in\N}$ and $(b_n)_{n\in\N}$ be weakly null sequences
of unit vectors in a Hilbert space. Suppose that
$|\ip{a_n}{b_n}|\le r<1$ for every $n$. Then there are indices
$n_1<n_2<\cdots$ such that
$(a_{n_1},b_{n_1},a_{n_2},b_{n_2},\ldots)$ is a Riesz sequence.
\end{lemma}

\begin{proof}
The Gram matrix of each pair has eigenvalues
$1\pm|\ip{a_n}{b_n}|$, both in $[1-r,1+r]$. By weak convergence,
we may choose $n_1<n_2<\cdots$ so that, for $\ell<k$, each of the
four inner products between the $k$th and $\ell$th selected pairs
has modulus at most $(1-r)2^{-k-\ell-2}$.

Write the Gram matrix of the first $N$ selected pairs as $D_N+E_N$,
where $D_N$ consists of the diagonal two-by-two blocks. Then
$(1-r)I\le D_N\le(1+r)I$. The absolute row and column sums of $E_N$
are at most $(1-r)/2$, so the Schur estimate gives
$\|E_N\|\le(1-r)/2$. The resulting upper and lower Riesz bounds
are independent of $N$.
\end{proof}

\subsection{The geometric criterion}

Let $K$ be a reproducing kernel on $X$ with $K(x,x)>0$ for every
$x\in X$. For the normalized kernel vectors $u_x=K_x/\sqrt{K(x,x)}$,
write
\[
 \Gamma_K(x,y)=\ip{u_y}{u_x}
 =\frac{K(x,y)}{\sqrt{K(x,x)K(y,y)}},
 \qquad
 d_K(x,y)=\sqrt{1-|\Gamma_K(x,y)|^2}.
\]
Since $d_K(x,y)=\|P_{u_x}-P_{u_y}\|$, the function $d_K$ is a
pseudometric \cite[Section~4]{ARSWDistance}. An indexed family
$(x_j)_{j\in J}$ is separated if $d_K(x_i,x_j)\ge\delta$ for some
$\delta>0$ and all distinct $i,j\in J$.

\Needspace{4\baselineskip}
We consider kernels satisfying the following condition.
\begin{description}
\item[\textup{(SC)}] A finite or countable indexed family is
multiplier interpolating if and only if it is separated and its
normalized kernel vectors form a Bessel family.
\end{description}
For $f\in\HH(K)$ we have
$\langle f,u_{x_j}\rangle=f(x_j)/\sqrt{K(x_j,x_j)}$.
Thus the Bessel condition means that some $C<\infty$ satisfies
$\sum_j |f(x_j)|^2/K(x_j,x_j)\le C\|f\|^2$ for every $f\in\HH(K)$.
Equivalently, $\sum_j K(x_j,x_j)^{-1}\delta_{x_j}$ is a Carleson
measure for $\HH(K)$, where $\delta_x$ denotes unit point mass at $x$.

Write $x\sim_K y$ if $d_K(x,y)=0$. In this case the kernel vectors
are collinear, so $M_\varphi^*K_x=\overline{\varphi(x)}K_x$ gives
$\varphi(x)=\varphi(y)$ for every multiplier $\varphi$. Conversely,
under \textup{(SC)}, a pair at positive kernel distance is
interpolating and hence distinguished by some multiplier.

By \cite[Theorem~2.2]{CFT}, a Bessel family of normalized kernel
vectors splits into finitely many separated Bessel subfamilies.
Under \textup{(SC)}, the nodes in each subfamily are therefore
multiplier interpolating. If the normalized kernel vectors form a
Riesz sequence with lower bound $A>0$, then each two-point Gram
matrix has smallest eigenvalue $1-|\Gamma_K(x_i,x_j)|\ge A$ for
$i\ne j$. Thus the nodes are separated, and the upper Riesz bound
gives the Bessel condition. By \textup{(SC)}, the whole family is
multiplier interpolating.

For a finite list $\mathbf{x}=(x_1,\ldots,x_N)$ in the domain of a
kernel $K$ and weights $a\in[0,\infty)^N$, write
$Q_K(\mathbf{x};a)=\|\sum_{j=1}^N a_jP_{u_{x_j}}\|$.
For a map $\Phi:X\to Y$ between the domains of $K$ and $L$, write
$\Phi\mathbf{x}=(\Phi(x_1),\ldots,\Phi(x_N))$ and
$v_x=L_{\Phi(x)}/\sqrt{L(\Phi(x),\Phi(x))}$.

\begin{theorem}\label{thm:sc}
Let $K$ and $L$ be kernels on $X$ and $Y$, respectively, satisfying
\textup{(SC)}. A map $\Phi:X\to Y$ preserves multiplier interpolation
in both directions for finite and countable indexed families if and
only if the following conditions hold.
\begin{enumerate}
\item For all $x,y\in X$,
$d_K(x,y)=0 \Longleftrightarrow d_L(\Phi(x),\Phi(y))=0$.

\item There is a constant $C\ge1$ such that, for every finite list
$\mathbf{x}=(x_1,\ldots,x_N)$ in $X$ and every $a\in[0,\infty)^N$,
\begin{equation}\label{eq:sc-projections}
 C^{-1}Q_K(\mathbf{x};a)
 \le Q_L(\Phi\mathbf{x};a)
 \le C Q_K(\mathbf{x};a).
\end{equation}

\item For any two sequences $(x_n)$ and $(y_n)$ in $X$ such that
$u_{x_n}\rightharpoonup0$ and $u_{y_n}\rightharpoonup0$,
\begin{equation}\label{eq:sc-pairs}
 d_K(x_n,y_n)\longrightarrow0
 \quad\Longleftrightarrow\quad
 d_L(\Phi(x_n),\Phi(y_n))\longrightarrow0.
\end{equation}
\end{enumerate}
Under condition \textup{(ii)} alone, every sequence $(x_n)$ in $X$
satisfies
$u_{x_n}\rightharpoonup0 \Longleftrightarrow
 v_{x_n}\rightharpoonup0$.
\end{theorem}

\begin{proof}
Applying Theorem~\ref{thm:automatic} in both directions shows that
\textup{(ii)} holds precisely when, for every finite or countable
indexed family $(x_j)_{j\in J}$, the family $(u_{x_j})_{j\in J}$
is Bessel if and only if $(v_{x_j})_{j\in J}$ is Bessel.
Suppose that $u_{x_n}\rightharpoonup0$. Every subsequence has a
Riesz subsequence by \cite[Lemma~3.4]{CFT2003}. Under \textup{(ii)},
the corresponding subsequence of $(v_{x_n})$ is Bessel and hence
weakly null. Thus every subsequence of $(v_{x_n})$ has a weakly null
subsequence, so $v_{x_n}\rightharpoonup0$. Interchanging the two
families gives the converse and proves the final assertion.

Suppose first that $\Phi$ preserves multiplier interpolation in both
directions. By \textup{(SC)}, two nodes form an interpolating pair
if and only if their kernel distance is positive. This gives
\textup{(i)}. If $(u_{x_j})_{j\in J}$ is Bessel, the corresponding
nodes split into finitely many multiplier interpolating subfamilies.
Their images are multiplier interpolating for $L$, so the normalized
kernel vectors in each image subfamily are Bessel. A finite union of
Bessel families is Bessel. Starting with $(v_{x_j})_{j\in J}$ gives
the converse by the same argument. This proves \textup{(ii)}.

If \textup{(iii)} fails, we may pass to a subsequence on which one
of the two distances tends to zero and the other stays bounded away
from zero. By hypothesis the two source sequences of normalized
kernel vectors are weakly null, and by \textup{(ii)} so are the two
image sequences. For the kernel whose distances stay bounded away
from zero, Lemma~\ref{lem:pairs} gives a subsequence of whole pairs
whose normalized kernel vectors form a Riesz sequence. The
corresponding nodes are therefore multiplier interpolating. For
the other kernel, the distances within the same pairs tend to zero,
so the family fails separation. This contradicts two-sided
preservation and proves \textup{(iii)}.

Conversely, assume \textup{(i)}--\textup{(iii)}. Fix an indexed
family $(x_j)_{j\in J}$ in $X$ and suppose that either $(x_j)_{j\in J}$
or $(\Phi(x_j))_{j\in J}$ is multiplier interpolating.
By \textup{(SC)} and \textup{(ii)}, both families of normalized
kernel vectors are Bessel. By \textup{(i)}, distinct indices in
the other family have positive kernel distance. If this family
fails separation, it is infinite. Enumerate it as $(z_j)_{j\ge1}$
and choose $i_n\ne j_n$ with $d(z_{i_n},z_{j_n})\to0$, where $d$
is its kernel distance. For each fixed $i$, weak nullity of the
Bessel sequence gives $d(z_i,z_j)\to1$ as $j\to\infty$. Since
$d(z_i,z_j)>0$ for $j\ne i$, it follows that
$\inf_{j\ne i}d(z_i,z_j)>0$. Thus both $i_n$ and $j_n$ tend to
infinity. The source kernel vectors along these two index sequences
are therefore weakly null. Condition \textup{(iii)} forces the
distances between the corresponding pairs in the interpolating
family to tend to zero, contradicting separation. Hence the other
family is separated and is multiplier interpolating by \textup{(SC)}.
\end{proof}

\begin{lemma}\label{lem:sc-diagonal}
Let $K$ be a reproducing kernel on $X$ with $K(\cdot,o)=1$ for some
$o\in X$. For every sequence $(x_n)$ in $X$, weak convergence
$u_{x_n}\rightharpoonup0$ implies $K(x_n,x_n)\to\infty$.
If $K_y$ is bounded on $X$ for every $y\in X$, the converse holds.
\end{lemma}

\begin{proof}
Since $K_o=1$, we have $\ip{K_o}{u_{x_n}}=K(x_n,x_n)^{-1/2}$.
Thus $u_{x_n}\rightharpoonup0$ implies $K(x_n,x_n)\to\infty$.
Conversely, if every $K_y$ is bounded and $K(x_n,x_n)\to\infty$,
then $|\ip{K_y}{u_{x_n}}|=|K(x_n,y)|/\sqrt{K(x_n,x_n)}\to0$
for each $y\in X$. The kernel vectors span a dense subspace of
$\HH(K)$ and $\|u_{x_n}\|=1$, so $u_{x_n}\rightharpoonup0$.
\end{proof}

Let $K$ be an irreducible complete Pick kernel normalized at $o$.
By the Agler--McCarthy representation theorem~\cite{AM},
\begin{equation}\label{eq:representation}
 K(x,y)=\frac{1}{1-\ip{b(x)}{b(y)}},
\end{equation}
where $b$ maps $X$ injectively into the open unit ball of a Hilbert
space and $b(o)=0$. In particular, $\Rea K(x,y)>0$ and, for each
fixed $y\in X$, $|K(x,y)|\le(1-\|b(y)\|)^{-1}$ for all $x\in X$.
Lemma~\ref{lem:sc-diagonal} therefore gives
$u_{x_n}\rightharpoonup0$ if and only if $K(x_n,x_n)\to\infty$.
Moreover, $K$ satisfies \textup{(SC)} by
\cite[Theorem~1.1]{AHMR}. See also \cite[Theorem~4.5]{HartzCR}.

\begin{corollary}\label{thm:preserver}
Let $K$ and $L$ be normalized irreducible complete Pick kernels on
$X$ and $Y$, respectively. A map $\Phi:X\to Y$ preserves multiplier
interpolation in both directions for finite and countable indexed
families if and only if the following conditions hold.
\begin{enumerate}
\item The map $\Phi$ is injective.

\item There is a constant $C\ge1$ such that, for every finite list
$x_1,\ldots,x_N$ in $X$ and all nonnegative weights $a_1,\ldots,a_N$,
\begin{equation}\label{eq:two-sided}
 C^{-1}\left\|\sum_{j=1}^N a_jP_{u_{x_j}}\right\|
 \le \left\|\sum_{j=1}^N a_jP_{v_{x_j}}\right\|
 \le C\left\|\sum_{j=1}^N a_jP_{u_{x_j}}\right\|.
\end{equation}

\item For any two sequences $(x_n)$ and $(y_n)$ in $X$ such that
$K(x_n,x_n)\to\infty$ and $K(y_n,y_n)\to\infty$, we have
$d_K(x_n,y_n)\to0$ if and only if
$d_L(\Phi(x_n),\Phi(y_n))\to0$.
\end{enumerate}
Condition \textup{(ii)} alone implies that, for every sequence
$(x_n)$ in $X$, $K(x_n,x_n)\to\infty$ if and only if
$L(\Phi(x_n),\Phi(x_n))\to\infty$.
\end{corollary}

\begin{proof}
Both kernels satisfy \textup{(SC)}. By irreducibility, condition
\textup{(i)} of Theorem~\ref{thm:sc} reduces to injectivity of
$\Phi$. For each kernel, Lemma~\ref{lem:sc-diagonal} identifies
weak convergence of normalized kernel vectors to zero with
divergence of the kernel diagonal. Applying this to condition
\textup{(iii)} and to the final assertion of Theorem~\ref{thm:sc}
gives the result.
\end{proof}

\begin{example}\label{ex:sc-distance}
There exist a normalized irreducible complete Pick kernel $K$ on $\N$
and a multiplier interpolating sequence $\Lambda$ such that, for every
$L>1$, some $L$-bi-Lipschitz involution of $(\N,d_K)$ sends $\Lambda$
to a noninterpolating sequence.
\end{example}

\begin{proof}
Set $K(m,n)=1+(n-1)\delta_{mn}$, where $\delta_{mn}$ is the Kronecker
delta. Let $(e_n)_{n\ge1}$ be the standard orthonormal basis of $\ell^2$.
Then $K$ is the Drury--Arveson kernel restricted to the points
$b_n=\sqrt{1-1/n}\,e_n$. Thus $K$ is irreducible, complete Pick, and
normalized at $1$. For $m\ne n$, we have $d_K(m,n)^2=1-1/(mn)\ge1/2$.
Thus every family of distinct nodes is separated. On a finite set $F\subset\N$, the
normalized Gram matrix is $\operatorname{diag}(1-1/n)_{n\in F}+vv^*$,
where $v=(n^{-1/2})_{n\in F}$. Its norm lies between $\|v\|^2$ and
$1+\|v\|^2$. Hence, by \textup{(SC)}, a set $S\subset\N$ is multiplier
interpolating if and only if $\sum_{n\in S}1/n<\infty$.

Take $\Lambda=(2^k)_{k\ge1}$. For $N\ge1$, let $\Phi_N$ exchange
$2^k$ and $2k+1$ for each $k\ge N$ and fix all other integers.
Its image of $\Lambda$ contains a tail of the odd integers and is
therefore not interpolating. Every permutation fixing $1,\ldots,N$
is $\sqrt{1+1/N}$-bi-Lipschitz. Indeed, any distance it changes lies
in $[\sqrt{N/(N+1)},1]$ both before and after the permutation.
This applies to $\Phi_N$, and $\sqrt{1+1/N}\to1$.
\end{proof}

Chalmoukis, Dayan and Hartz constructed sequences $(z_j)$ in weighted
Dirichlet and Drury--Arveson spaces for which there are multipliers
$\varphi_n$ of uniformly bounded norm with $\varphi_n(z_j)=\delta_{nj}$,
although $(z_j)$ is not multiplier interpolating~\cite{CDH}.
In Example~\ref{ex:sc-distance}, an involution with bi-Lipschitz constant
arbitrarily close to one carries an interpolating sequence to a
noninterpolating one.

\section{Boundary recovery on the ball}\label{sec:radial}

Corollary~\ref{cor:disk-escape-diagonal} characterizes when every
interpolation preserver $\Phi$ on the disk satisfies
$|z_n|\to1 \Longleftrightarrow |\Phi(z_n)|\to1$ for every sequence
$(z_n)$ in the disk. Let $\mathbb B_d$ be the unit ball in $\C^d$,
where $1\le d<\infty$, and write $S=\partial\mathbb B_d$. We ask
when every interpolation preserver $\Phi$ on $\mathbb B_d$ admits
a homeomorphism $h:S\to S$ such that $\Phi(z_n)\to h(\xi)$ whenever
$z_n\to\xi\in S$.

For a reproducing kernel $K$ on $\mathbb B_d$, let $\mathcal P(K)$
denote the monoid of self-maps of $\mathbb B_d$ that preserve
multiplier interpolation in both directions. When every such map has
a homeomorphic boundary trace, write $\mathcal B(K)$ for the set of
these traces and $\mathcal I(K)$ for the submonoid of preservers
with identity trace. For a monoid $M$, write $M^\times$ for its group
of invertible elements.

\subsection{Boundary traces and radial depth}

Let $D$ be a metric inducing the usual topology on $S$. Fix $0<a<1$
and a sequence $(e_j)_{j\ge1}$ of positive numbers such that
$e_{j+1}\le a e_j$ for all $j\ge1$. Set
$N_e(u)=\#\{j\ge1:e_j\ge u\}$ for $u>0$ and $N_e(0)=\infty$.
For $\xi,\eta\in S$, put $\tau(\xi,\eta)=1+N_e(D(\xi,\eta))$.
Let $s:[0,1)\to[1,\infty)$ be an increasing bijection. Write
$r_t=s^{-1}(t)$ for $t\ge1$ and $s(z)=s(\|z\|)$ for $z\in\mathbb B_d$.

\begin{theorem}\label{inv:ray}
Let $K$ be a reproducing kernel on $\mathbb B_d$, normalized at zero
and satisfying \textup{(SC)}. Suppose that
\begin{equation}\label{inv:min}
 K(r_s\xi,r_t\eta)=\min\{s,t,\tau(\xi,\eta)\}+O(1)
\end{equation}
uniformly for $s,t\ge1$ and $\xi,\eta\in S$.
Then every $\Phi\in\mathcal P(K)$ has a unique boundary trace
$g\in\operatorname{Homeo}(S)$.
Write $b_\xi(t)=s(\Phi(r_t\xi))$ for the depth of the image point
and, whenever $\Phi(r_t\xi)\ne0$, write
$A_\xi(t)=\Phi(r_t\xi)/\|\Phi(r_t\xi)\|$ for its direction.
\begin{enumerate}
\item The image directions approach the trace at a rate satisfying
\begin{equation}\label{inv:shadow}
 \liminf_{t\to\infty}\inf_{\xi\in S}
 \frac{\tau(A_\xi(t),g\xi)}{b_\xi(t)}\ge1.
\end{equation}

\item The trace determines the image depth asymptotically:
\begin{equation}\label{inv:recover}
 b_\xi(\tau(\xi,\eta))\sim\tau(g\xi,g\eta)
 \qquad\text{as }0<D(\xi,\eta)\to0.
\end{equation}
Here the asymptotic equivalence is uniform over all such pairs.
\end{enumerate}
The conclusions remain valid with $\tau$ replaced by any function
$\tau'\ge1$ such that $\tau'(\xi,\xi)=\infty$ and
$\tau'=\tau+O(1)$ uniformly off the diagonal.
\end{theorem}

\begin{proof}
Along each radius, we use the Bessel bound at geometrically increasing
depths and the decay of $e_j$ to prove convergence of the image directions.
The reverse implication in \eqref{eq:sc-pairs} then rules out a fixed
relative drop in image depth and allows us to compare points on two radii.

Fix $\Phi\in\mathcal P(K)$ and write
$L(r_t\xi,r_u\eta)=\min\{t,u,\tau(\xi,\eta)\}$.
By \eqref{inv:min}, $K(z,z)=s(z)+O(1)$ and
$|K(y,z)|\le s(y)+O(1)$. Since $K$ is normalized at zero,
$K(z,z)\ge1$ and hence $K(z,z)\asymp s(z)$.
Lemma~\ref{lem:sc-diagonal} gives $u_{z_n}\rightharpoonup0$
exactly when $\|z_n\|\to1$. For $t,u\to\infty$, we have
$|\Gamma_K(r_t\xi,r_u\eta)|=L(r_t\xi,r_u\eta)/\sqrt{tu}+o(1)$,
uniformly in $\xi,\eta\in S$.
Thus
\begin{equation}\label{inv:close}
 d_K(r_t\xi,r_u\eta)\to0
 \quad\Longleftrightarrow\quad
 u/t\to1
 \quad\text{and}\quad
 \liminf\frac{\tau(\xi,\eta)}{t}\ge1.
\end{equation}
The geometric decay of the $e_j$ gives $N_e(cv)=N_e(v)+O_c(1)$
for every fixed $c>0$, uniformly in $v>0$. Taking $c=2$ and using
the triangle inequality for $D$, we obtain
$\tau(\xi,\zeta)\ge \min\{\tau(\xi,\eta),\tau(\eta,\zeta)\}-C_a$
for some $C_a$ depending only on $a$.

By Theorem~\ref{thm:sc}\textup{(ii)} and the weak convergence
criterion above, $\|z_n\|\to1$ if and only if $\|\Phi(z_n)\|\to1$
for every sequence $(z_n)$ in $\mathbb B_d$. Thus $b_\xi(t)\to\infty$
uniformly in $\xi$ as $t\to\infty$, while the image depths are
uniformly bounded on bounded depth intervals. In particular,
$A_\xi(t)$ is defined for all sufficiently large $t$.
For points on the same radius, \eqref{inv:close} and \eqref{eq:sc-pairs}
give, uniformly in $\xi$,
\begin{equation}\label{inv:radial-depth}
 t\to\infty,\quad v/t\to1
 \quad\Longrightarrow\quad b_\xi(v)/b_\xi(t)\to1.
\end{equation}
Under the same hypotheses, \eqref{inv:close} applied to the images gives
$\liminf \tau(A_\xi(t),A_\xi(v))/b_\xi(t)\ge1$, uniformly in $\xi$.

Fix $0<\varepsilon<1/2$. There is a $\lambda>1$ such that, for all
sufficiently large $t$ and all $t\le v\le\lambda t$,
$D(A_\xi(t),A_\xi(v))\le e_{\lfloor(1-\varepsilon/2)b_\xi(t)\rfloor}$
uniformly in $\xi$. Otherwise there would be counterexamples with
$t\to\infty$ and $v/t\to1$ for which the definition of $N_e$ gives
$\tau(A_\xi(t),A_\xi(v))\le\lfloor(1-\varepsilon/2)b_\xi(t)\rfloor$,
contradicting the preceding lower bound.

Put $t_j=t\lambda^j$ for $j\ge0$, and let $G$ be the Gram matrix of
the normalized kernel vectors at the points $r_{t_j}\xi$.
By \eqref{inv:min}, its entries satisfy
$|G_{ij}|\le C\lambda^{-|i-j|/2}$.
Let $G_N=(G_{ij})_{0\le i,j\le N}$. Its absolute row and column sums
are bounded by $C(1+2\sum_{h\ge1}\lambda^{-h/2})$, uniformly in
$N,t,\xi$. By the Schur estimate,
$\|\sum_{j=0}^N P_{u_{r_{t_j}\xi}}\|=\|G_N\|\lesssim_\lambda 1$.
Putting $w_j=\Phi(r_{t_j}\xi)$ and applying \eqref{eq:sc-projections}
with unit weights gives $\|\sum_{j=0}^N P_{u_{w_j}}\|\le C_\lambda$.
Since $1=K(\cdot,0)$ is a unit vector and
$\langle P_{u_{w_j}}1,1\rangle=1/K(w_j,w_j)$, we obtain
$\sum_{j=0}^N 1/K(w_j,w_j)\le C_\lambda$ for every $N$.
As $K(w_j,w_j)\asymp b_\xi(t_j)$, it follows that
$\sum_{j\ge0}1/b_\xi(t_j)\lesssim_\lambda 1$.

For $u\ge t$, put $m=\inf_{t\le v\le u}b_\xi(v)$. For $b\ge m$
with $m$ sufficiently large, the ratio of
$e_{\lfloor(1-\varepsilon/2)b\rfloor}$ to
$e_{\lfloor(1-\varepsilon)m\rfloor}$ is at most
$a^{\varepsilon b/2-1}\le C_\varepsilon/b$.
Choose $J$ so that $t_J\le u<t_{J+1}=\lambda t_J$.
By the triangle inequality, we can bound $D(A_\xi(t),A_\xi(u))$
by summing the preceding estimate over the successive pairs of
depths $t_0,t_1,\ldots,t_J,u$.
The bound on $\sum_{j\ge0}1/b_\xi(t_j)$ gives
\begin{equation}\label{inv:segment}
 D(A_\xi(t),A_\xi(u))
 \le C_\varepsilon e_{\lfloor(1-\varepsilon)m\rfloor}.
\end{equation}
As $t\to\infty$, the infimum $m$ tends to infinity uniformly in
$\xi$ and $u\ge t$. Thus $A_\xi(t)$ is Cauchy along each radius,
uniformly in $\xi$. By compactness of $S$, the limit
$g\xi=\lim_{t\to\infty}A_\xi(t)$ exists, and convergence is uniform
in $\xi$.

To prove continuity of $g$, let $0<D(\xi,\eta)\to0$ and put
$t=\tau(\xi,\eta)$. Then $t\to\infty$ and
$d_K(r_t\xi,r_t\eta)\to0$ by \eqref{inv:close}. The kernel distance
between their images also tends to zero, so \eqref{inv:close} gives
$D(A_\xi(t),A_\eta(t))\to0$. Uniform radial convergence yields
$D(g\xi,g\eta)\to0$. If $z_n\to\xi\in S$, the directions of $z_n$
tend to $\xi$ and their depths tend to infinity. By continuity of
$g$, uniform radial convergence, and preservation of escape,
$\Phi(z_n)\to g\xi$. Hence $g$ is a boundary trace, uniquely
determined by the radial limits.

To prove \textup{(i)}, put $m_\xi(t)=\inf_{v\ge t}b_\xi(v)$.
We claim that $m_\xi(t)/b_\xi(t)\to1$ uniformly in $\xi$.
Otherwise, rounding depths to integers by \eqref{inv:radial-depth},
we may choose integer depths
$t<u$, with $t\to\infty$, such that $b_\xi(u)\le(1-\delta)b_\xi(t)$
for some fixed $0<\delta<1$. Put $B=(1-\delta/2)b_\xi(t)$ and let
$k<t<\ell$ be the nearest integers on either side of $t$ at which
$b_\xi\le B$. Both exist since $b_\xi(1)=s(\Phi(0))$ is fixed
and $b_\xi(u)<B$. As $b_\xi(k+1)>B\to\infty$, boundedness of
image depths on bounded intervals gives $k\to\infty$. By the choice of
$k$ and $\ell$, the image depth exceeds $B$ at each integer strictly
between them. Applying \eqref{inv:radial-depth} to $k,k+1$ and to
$\ell-1,\ell$ gives $b_\xi(k)\sim b_\xi(\ell)\sim B$. For
$v\in[k,\ell]$, the same estimate gives
$b_\xi(v)/b_\xi(\lfloor v\rfloor)\to1$ uniformly, since $k\to\infty$.
Hence $b_\xi(v)\ge(1-o(1))B$ throughout $[k,\ell]$.

Apply \eqref{inv:segment} on $[k,\ell]$. Since
$N_e(Ce_j)\ge j-O_C(1)$ for each fixed $C>0$, we obtain
$\liminf \tau(A_\xi(k),A_\xi(\ell))/B\ge1-\varepsilon$.
Since the estimate holds for every $0<\varepsilon<1/2$, the lower
limit is at least $1$. As $b_\xi(k)\sim b_\xi(\ell)\sim B$,
\eqref{inv:close} gives $d_K(\Phi(r_k\xi),\Phi(r_\ell\xi))\to0$.
By the reverse implication in \eqref{eq:sc-pairs},
$d_K(r_k\xi,r_\ell\xi)\to0$, so \eqref{inv:close} gives
$\ell/k\to1$. Since $k<t<\ell$, we have $t/k\to1$ as well.
By \eqref{inv:radial-depth}, $b_\xi(t)\sim b_\xi(k)\sim B$,
contradicting $B=(1-\delta/2)b_\xi(t)$. This proves the claim.

In \eqref{inv:segment}, replace $m$ by its lower bound $m_\xi(t)$
and let $u\to\infty$. Since $m_\xi(t)\sim b_\xi(t)$ uniformly in
$\xi$, the bound $N_e(Ce_j)\ge j-O_C(1)$ shows that the lower limit in
\eqref{inv:shadow} is at least $1-\varepsilon$. Letting
$\varepsilon\downarrow0$ proves \eqref{inv:shadow}.

We next compare points on two radii when the ratio of their image
depths tends to one.
Suppose $b_\xi(k)\sim b_\eta(\ell)\sim B$ as $B\to\infty$ and
$\liminf \tau(g\xi,g\eta)/B\ge1$. Since image depths are uniformly
bounded on bounded depth intervals, $k,\ell\to\infty$. Thus the
normalized kernel vectors at $r_k\xi$ and $r_\ell\eta$ tend weakly
to zero. By \eqref{inv:shadow} and the three-point inequality for
$\tau$, we have
$\liminf \tau(A_\xi(k),A_\eta(\ell))/B\ge1$. Thus the kernel
distance between the image points tends to zero by \eqref{inv:close}.
Applying \eqref{eq:sc-pairs} in reverse gives
$d_K(r_k\xi,r_\ell\eta)\to0$. By \eqref{inv:close}, we then have
\begin{equation}\label{inv:two-radii}
 \ell/k\to1,\qquad \liminf \tau(\xi,\eta)/k\ge1.
\end{equation}

To prove injectivity, suppose that $g\xi=g\eta$. For each sufficiently
large $B$, let $k$ and $\ell$ be the first integer depths on the
respective radii for which $b_\xi(k)\ge B$ and $b_\eta(\ell)\ge B$.
Both depths tend to infinity as $B\to\infty$. Since
$b_\xi(k-1)<B\le b_\xi(k)$, \eqref{inv:radial-depth} gives
$b_\xi(k)\sim B$. Likewise, $b_\eta(\ell)\sim B$.
Since $\tau(g\xi,g\eta)=\infty$, \eqref{inv:two-radii} gives
$\liminf_{B\to\infty}\tau(\xi,\eta)/k\ge1$. As $k\to\infty$, this
forces $\tau(\xi,\eta)=\infty$, hence $\xi=\eta$. Since $S$ is compact, the continuous injection $g:S\to S$ is an
embedding and hence a homeomorphism by \cite[Corollary~2B.4]{Hatcher}.

To prove \textup{(ii)}, let $\xi,\eta\in S$ be distinct with
$D(\xi,\eta)\to0$, and put $t=\tau(\xi,\eta)$. Then $t\to\infty$,
and \eqref{inv:close} gives $d_K(r_t\xi,r_t\eta)\to0$.
By \eqref{eq:sc-pairs}, the kernel distance between their images
also tends to zero. Applying \eqref{inv:close} to the images gives
$b_\eta(t)\sim b_\xi(t)$ and
$\liminf \tau(A_\xi(t),A_\eta(t))/b_\xi(t)\ge1$.
By \eqref{inv:shadow} on both radii and $b_\eta(t)\sim b_\xi(t)$,
the same lower bound holds with the numerator replaced by either
$\tau(g\xi,A_\xi(t))$ or $\tau(A_\eta(t),g\eta)$.
Applying the three-point inequality twice along
$g\xi,A_\xi(t),A_\eta(t),g\eta$ and using $b_\xi(t)\to\infty$,
we obtain $\liminf \tau(g\xi,g\eta)/b_\xi(t)\ge1$.

For the upper bound, suppose that along a subsequence
$\tau(g\xi,g\eta)\ge(1+\delta)b_\xi(t)$ for some $\delta>0$.
Set $B=(1+\delta/2)b_\xi(t)$. Since $b_\eta(t)\sim b_\xi(t)$,
both image depths at $t$ are below $B$ for all sufficiently large $t$.
Let $k$ and $\ell$ be the first integers greater than $t$ for which
$b_\xi(k)\ge B$ and $b_\eta(\ell)\ge B$, respectively. Such integers
exist since both image depths tend to infinity, and \eqref{inv:radial-depth} gives
$b_\xi(k)\sim b_\eta(\ell)\sim B$. Since $\tau(g\xi,g\eta)\ge B$,
\eqref{inv:two-radii} gives
$\liminf \tau(\xi,\eta)/k=\liminf t/k\ge1$. As $k\ge t$, it follows
that $k/t\to1$. By \eqref{inv:radial-depth}, $b_\xi(k)\sim b_\xi(t)$,
contradicting $b_\xi(k)\ge(1+\delta/2)b_\xi(t)$.
This proves \eqref{inv:recover}.

Replacing $\tau$ by $\tau'$ changes the minimum in \eqref{inv:min}
by $O(1)$. Since $b_\xi(t)\to\infty$ uniformly in $\xi$ and both
scales are infinite on the diagonal, \eqref{inv:shadow} also holds
for $\tau'$. For \eqref{inv:recover}, put $t=\tau(\xi,\eta)$.
As $0<D(\xi,\eta)\to0$, we have $\tau'(\xi,\eta)=t+O(1)$, so
\eqref{inv:radial-depth} gives
$b_\xi(\tau'(\xi,\eta))\sim b_\xi(t)$. By \eqref{inv:recover},
$b_\xi(t)\sim\tau(g\xi,g\eta)\sim\tau'(g\xi,g\eta)$, since the
last two quantities differ by $O(1)$ and tend to infinity.
\end{proof}

\begin{corollary}\label{inv:same-trace}\label{inv:identity}
Under the hypotheses of Theorem~\ref{inv:ray}, the following hold.
\begin{enumerate}
\item Two preservers $F,G\in\mathcal P(K)$ have the same trace if and only if
$d_K(Fz,Gz)\to0$ as $\|z\|\to1$.
\item A map $\Psi$ is a preserver with identity trace if and only if
$z\sim_K w\Longleftrightarrow\Psi z\sim_K\Psi w$ for all $z,w$,
$\Psi$ takes compact subsets into relatively compact subsets, and
$d_K(z,\Psi z)\to0$ as $\|z\|\to1$.
\end{enumerate}
\end{corollary}

\begin{proof}
For \textup{(i)}, write $b_\xi^T,A_\xi^T$ for the image depth and
direction of $T=F,G$. Suppose both maps have trace $h$. Write
$z=r_s\xi$ and put $n=\lfloor s\rfloor$. For all sufficiently large $n$, connectedness
of $S$ and $\min_{\xi\in S}D(\xi,-\xi)>0$ allow us to choose $\eta$
with $D(\xi,\eta)=e_{n-1}$, so that $\tau(\xi,\eta)=n$. Since
$n/s\to1$, \eqref{inv:radial-depth} and \eqref{inv:recover}
give $b_\xi^F(s)\sim\tau(h\xi,h\eta)\sim b_\xi^G(s)$ uniformly
in $\xi$. By \eqref{inv:shadow} for both maps and the three-point
inequality through $h\xi$, we have
$\tau(A_\xi^F(s),A_\xi^G(s))\ge(1-o(1))b_\xi^F(s)$.
Thus \eqref{inv:close} gives $d_K(Fz,Gz)\to0$ as $\|z\|\to1$.
Conversely, if $d_K(Fz,Gz)\to0$ at the boundary, then along each
radius both image depths tend to infinity and \eqref{inv:close}
gives $D(A_\xi^F(s),A_\xi^G(s))\to0$. Hence the radial limits agree.

For \textup{(ii)}, suppose first that $\Psi$ is a preserver with
identity trace. The equivalence for $\sim_K$ follows from
Theorem~\ref{thm:sc}\textup{(i)}. Since $\|\Psi(z_n)\|\to1$ implies
$\|z_n\|\to1$, $\Psi$ takes compact sets into relatively compact sets.
Applying \textup{(i)} to $\Psi$ and the identity map gives
$d_K(z,\Psi z)\to0$ as $\|z\|\to1$.

Conversely, put $A=\Mult(\HH(K))$. For every infinite interpolating
sequence $(z_j)$, testing the Bessel bound from \textup{(SC)} on
$1=K_0$ gives $\sum_j K(z_j,z_j)^{-1}<\infty$. Since
$K(z,z)\asymp s(z)$, we have $\|z_j\|\to1$, so every relatively
compact set belongs to $\mathcal J_A$. As
$\delta_A(z,\Psi z)\le2d_K(z,\Psi z)\to0$ at the boundary, each
exceptional set $E_\epsilon$ of Proposition~\ref{general:exchange}
is relatively compact. Its image is relatively compact as well,
by the hypothesis on $\Psi$ applied to $\overline{E_\epsilon}$.
Under \textup{(SC)}, $z\sim_K w$ is equivalent to $\delta_z=\delta_w$
on $A$. Proposition~\ref{general:exchange} therefore gives
two-sided preservation, and \textup{(i)} gives
$\partial\Psi=\mathrm{id}$.
\end{proof}

Let $F$ be a bijective preserver with trace $h$ whose inverse has
trace $h^{-1}$. Since boundary traces compose, we have
\begin{equation}\label{eq:trace-factor}
 \{\Phi\in\mathcal P(K):\partial\Phi=h\}
 =\{\Psi\circ F:\Psi\in\mathcal I(K)\},
 \qquad \Psi=\Phi\circ F^{-1}.
\end{equation}

For a prescribed circle homeomorphism $g$, we construct a disk
homeomorphism $S_g$ with trace $g$ by letting $g$ act on boundary
arcs. Theorem~\ref{inv:split} gives a criterion for $S_g$ to
preserve interpolation when $g\in\mathcal B(K)$.
Write $\mathbb T=\partial\D$ and normalize arc length by $|\mathbb T|=1$.
For $z=r\xi\ne0$, let $I_z$ be the closed arc centered at $\xi$ with
$|I_z|=1-r$. Given a circle homeomorphism $g$, define its arc extension $S_g$ by
$S_g(0)=0$ and $I_{S_gz}=g(I_z)$ for $z\ne0$.
For orientation-preserving $g$, the ordered endpoints of $I_z$
identify $S_g$ with the disk action in
\cite[Introduction, Application~III]{CM}, whose boundary action is $g$.
For either orientation, the midpoint and length of $g(I_z)$ vary
continuously with $z\ne0$. As $z\to0$, the arc complementary to $I_z$
has length tending to zero. By uniform continuity of $g$, its image
also has length tending to zero, so $|S_gz|=1-|g(I_z)|\to0$.
As $z\to\xi\in\mathbb T$, the arcs $g(I_z)$ shrink to $g(\xi)$.
The arc formula gives $S_g\circ S_f=S_{g\circ f}$ and
$S_g^{-1}=S_{g^{-1}}$. Thus $S_g$ is a disk homeomorphism with trace $g$.

\begin{theorem}\label{inv:split}
Let $K$ be a disk kernel satisfying the hypotheses of
Theorem~\ref{inv:ray} with $D(\xi,\eta)=|\xi-\eta|$, and assume that
$s(r)=1+N_e(1-r)+O(1)$.
\begin{enumerate}
\item Let $g\in\mathcal B(K)$. Its arc extension $S_g$ preserves
interpolation in both directions if and only if the equivalence
$z\sim_K w \Longleftrightarrow S_g z\sim_K S_g w$ holds for all
$z,w\in\D$. When this condition holds, every preserver $\Phi$ with
trace $g$ factors uniquely as $\Phi=\Psi\circ S_g$ with
$\Psi\in\mathcal I(K)$.

\item Suppose that every $g\in\mathcal B(K)$ satisfies the condition
on $\sim_K$ in \textup{(i)}. Then $\mathcal B(K)$ is a group under
composition, and $g\mapsto S_g$ is a multiplicative section of the
trace map $\partial:\mathcal P(K)^\times\to\mathcal B(K)$.
Consequently, the group of bijective preservers satisfies
$\mathcal P(K)^\times\simeq\mathcal I(K)^\times\rtimes\mathcal B(K)$.
\end{enumerate}
\end{theorem}
\begin{proof}
For \textup{(i)}, fix $g\in\mathcal B(K)$ and choose
$\Phi\in\mathcal P(K)$ with trace $g$. Write $z=r_s\xi$ and set
$b_\xi(t)=s(\Phi(r_t\xi))$. Put $\ell=|g(I_z)|$ and choose an endpoint $\eta$ of $I_z$ maximizing
$|g\xi-g\eta|$. By uniform continuity of $g$, the image arcs are
uniformly short for large $s$. Since $g\xi\in g(I_z)$, we have
$|g\xi-g\eta|\asymp\ell$, while $|\xi-\eta|\asymp1-r_s$.
Using $N_e(Cu)=N_e(u)+O_C(1)$ and the hypothesis on $s$, we obtain
$t=\tau(\xi,\eta)=s+O(1)$ and $s(S_gz)=\tau(g\xi,g\eta)+O(1)$.
By \eqref{inv:recover} and \eqref{inv:radial-depth},
$s(S_gz)\sim b_\xi(t)\sim b_\xi(s)$ uniformly in $\xi$.
The midpoint $\zeta$ of $g(I_z)$ satisfies $|\zeta-g\xi|\lesssim\ell$,
so $\tau(\zeta,g\xi)\ge s(S_gz)-O(1)$. By \eqref{inv:shadow} and
the three-point inequality through $g\xi$,
$\tau(\zeta,A_\xi(s))\ge(1-o(1))b_\xi(s)$.
Thus \eqref{inv:close} gives $d_K(\Phi z,S_gz)\to0$ as $|z|\to1$.

If $S_g$ is a preserver, the equivalence for $\sim_K$ follows from
Theorem~\ref{thm:sc}\textup{(i)}. Conversely, assume this equivalence
and put $\Psi=\Phi\circ S_g^{-1}$. Both factors preserve and reflect
$\sim_K$. Moreover, $\Phi$ takes compact sets into relatively compact
sets because $|\Phi(z_n)|\to1$ implies $|z_n|\to1$, and $S_g^{-1}$
takes compact sets to compact sets. Writing $w=S_gz$, we get
$d_K(\Psi w,w)=d_K(\Phi z,S_gz)\to0$ as $|w|\to1$, since $S_g^{-1}$
extends homeomorphically to the closed disk.
Corollary~\ref{inv:identity}\textup{(ii)} gives
$\Psi\in\mathcal I(K)$. Since $\Phi=\Psi\circ S_g$ and both $\Phi$
and $\Psi$ preserve interpolation in both directions, so does $S_g$.
Its inverse $S_{g^{-1}}$ is therefore a preserver, and
\eqref{eq:trace-factor} gives the unique factorization.

For \textup{(ii)}, part \textup{(i)} gives a bijective preserver $S_g$
for every $g\in\mathcal B(K)$, with inverse $S_{g^{-1}}$.
Thus the trace homomorphism from $\mathcal P(K)^\times$ to
$\operatorname{Homeo}(\mathbb T)$ has image $\mathcal B(K)$ and
kernel $\mathcal I(K)^\times$.
Since $\partial S_g=g$ and $S_{g\circ f}=S_g\circ S_f$, the map
$g\mapsto S_g$ is a homomorphic section. This gives the asserted
semidirect product, with $g$ acting by
$\Psi\mapsto S_g\circ\Psi\circ S_g^{-1}$.
\end{proof}

\subsection{Simultaneous radial realization of circle homeomorphisms}

For a circle homeomorphism $h$, define its radial extension $F_h$ by
$F_h(0)=0$ and $F_h(r\xi)=rh(\xi)$ for $0<r<1$ and $\xi\in\mathbb T$.
Given $H\subseteq\operatorname{Homeo}(\mathbb T)$, we ask whether
there is a single kernel $K_e$ in the family below for which
$F_h\in\mathcal P(K_e)$ for every $h\in H$.

Let $e=(e_j)_{j\ge1}$ satisfy $0<e_1\le1/4$ and
$0<e_{j+1}\le e_j/4$ for all $j\ge1$, and set
\begin{equation}\label{inv:kernel}
 A_e(t)=1-\sum_{j\ge1}e_j+
        \sum_{j\ge1}\frac{e_j}{1-(1-e_j)t},
 \qquad K_e(z,w)=A_e(z\bar w).
\end{equation}

For $|t|<1$, put $u=|1-t|$ and $q_j=e_j/[1-(1-e_j)t]$.
Since $\Rea(1-t)>0$, the denominator has modulus at least
$\max\{e_j,(1-e_j)u\}$. Thus $|q_j-1|\le u/e_j$ for $e_j\ge u$
and $|q_j|\le 2e_j/u$ for $e_j<u$. Summing these bounds using
$e_{j+1}\le e_j/4$ gives $A_e(t)=1+N_e(u)+O(1)$ uniformly on $\D$.

The coefficients of $A_e$ are the moments of the probability measure
$(1-\sum_j e_j)\delta_0+\sum_j e_j\delta_{1-e_j}$. They are positive
and log-convex by Cauchy--Schwarz, so Kaluza's criterion~\cite{Kaluza}
and \cite[Lemma~2.3]{HartzIso} give a normalized irreducible complete
Pick kernel $K_e$.

By positivity and the counting estimate, $s(r)=A_e(r^2)$ increases
continuously from $1$ to $\infty$. Write $r_t=s^{-1}(t)$ and put
$\tau(\xi,\eta)=1+N_e(|\xi-\eta|)$. For $0\le p\le1$ and $|c|\le1$,
the triangle inequality and $1-p\le |1-pc|$ give
\begin{equation}\label{radial:den-elementary}
 |1-pc|\asymp\max\{1-p,|1-c|\}.
\end{equation}
Take $p=r_s r_t$ and $c=\xi\bar\eta$. Since
$1-r_s r_t\asymp\max\{1-r_s^2,1-r_t^2\}$ and
$N_e(Cu)=N_e(u)+O_C(1)$, the counting estimate yields
$K_e(r_s\xi,r_t\eta)=\min\{s,t,\tau(\xi,\eta)\}+O(1)$
uniformly for $s,t\ge1$ and $\xi,\eta\in\mathbb T$.

\Needspace{12\baselineskip}
\begin{theorem}\label{inv:main}
Each $K_e$ in \eqref{inv:kernel} is a normalized irreducible complete Pick
kernel with an infinite interpolating sequence. Every preserver has a unique
circle homeomorphism as its trace. For $H\subseteq\operatorname{Homeo}(\partial\D)$
the following are equivalent.

\begin{enumerate}
\item There is one sequence $e$ in \eqref{inv:kernel} for which
$F_h\in\mathcal P(K_e)$ for every $h\in H$.
\item $H$ is contained in a countable union of compact subsets of
$\operatorname{Homeo}(\partial\D)$ in the uniform topology.
\end{enumerate}
For each $e$ satisfying \textup{(i)} and each $h\in H$, the map
$\Psi\mapsto\Psi\circ F_h$ is a bijection from $\mathcal I(K_e)$
onto the set of preservers in $\mathcal P(K_e)$ with trace $h$.
\end{theorem}
\begin{proof}
The moment calculation above shows that $K_e$ is a normalized
irreducible complete Pick kernel. Thus $K_e$ satisfies \textup{(SC)}
by \cite[Theorem~1.1 and the preceding discussion]{AHMR}.
Since $K_e(r,r)=A_e(r^2)\to\infty$ as $r\uparrow1$, every sequence
$r_n\uparrow1$ has a subsequence that is interpolating for
$\Mult(\HH(K_e))$ by \cite[Proposition~5.1]{AHMR}.
The minimum estimate above and Theorem~\ref{inv:ray} give every
$\Phi\in\mathcal P(K_e)$ a unique boundary trace in
$\operatorname{Homeo}(\mathbb T)$.

Suppose (i) holds. Since $F_h$ preserves depth, \eqref{inv:recover} gives
$\tau(h\xi,h\eta)/\tau(\xi,\eta)\to1$ uniformly as $0<|\xi-\eta|\to0$
for each fixed $h\in H$. On pairs with $|\xi-\eta|\ge\delta>0$, the image
chord has a positive minimum by compactness. Thus for each $h$ some integer
$m\ge1$ satisfies
\[
 m^{-1}\tau(\xi,\eta)\le\tau(h\xi,h\eta)\le m\tau(\xi,\eta),
 \qquad \xi\ne\eta .
\]
For fixed $m$, these two bounds give equicontinuity of the maps and of
their inverses, since $\tau\to\infty$ exactly when the chord tends to zero.
Arzel\`a--Ascoli gives subsequences along which both maps and inverses
converge uniformly. Their limits are mutual inverses, so the closure of
each class is compact in the homeomorphism group. These closures cover $H$.

Conversely, start with a countable family of compact subsets of the homeomorphism group whose union contains $H$. Taking finite unions and adjoining inverses gives increasing compact sets $C_j=C_j^{-1}$, $j\ge1$. Each is
equicontinuous. Given $0<e_1\le1/4$, choose $0<e_{j+1}\le e_j/4$
so that $|\xi-\eta|\le e_{j+1}$ implies $|h\xi-h\eta|\le e_j$ for every $h\in C_j$.
Fix $h\in C_m$. If $n=N_e(|\xi-\eta|)>m$, the choice of $e_n$ gives
$N_e(|h\xi-h\eta|)\ge n-1$. For $n\le m$ the loss is at most $m$. Applying this
also to $h^{-1}$ gives $|\tau(h\xi,h\eta)-\tau(\xi,\eta)|\le m$
for all distinct $\xi,\eta$.

Since $s(F_hz)=s(z)$, the preceding bound on $\tau$ and the minimum
estimate give
\[
 |K_e(F_hz,F_hw)-K_e(z,w)|\le C_h \qquad\text{for all } z,w\in\D.
\]
For a finite list $\mathbf{x}=(x_i)$ and nonnegative weights $a_i$,
let $G$ and $G_h$ be the Gram matrices of $(\sqrt{a_i}\,u_{x_i})$
and $(\sqrt{a_i}\,u_{F_hx_i})$, respectively.
Put $v_i=\sqrt{a_i/K_e(x_i,x_i)}$. Since
$K_e(F_hx_i,F_hx_i)=K_e(x_i,x_i)$, we have
$|(G_h-G)_{ij}|\le C_hv_iv_j$, and hence
$\|G_h-G\|\le C_h\|v\|^2$.
Normalization at zero implies that $K_e-1$ is positive semidefinite,
so both $G$ and $G_h$ dominate $vv^T$. Their norms are therefore
within a factor $1+C_h$ of one another. These norms are
$Q_{K_e}(\mathbf{x};a)$ and $Q_{K_e}(F_h\mathbf{x};a)$,
respectively, which proves \eqref{eq:sc-projections}.

Equation~\eqref{inv:close} also gives
$d_{K_e}(z_n,w_n)\to0$ if and only if
$d_{K_e}(F_hz_n,F_hw_n)\to0$ whenever $|z_n|,|w_n|\to1$.
Since $K_e$ is irreducible and $F_h$ is injective,
Theorem~\ref{thm:sc} gives $F_h\in\mathcal P(K_e)$.
The factorization follows from \eqref{eq:trace-factor} and
$F_h^{-1}=F_{h^{-1}}$.
\end{proof}

\begin{corollary}\label{inv:size}
The family of trace sets $\mathcal B(K_e)$ for the kernels in
\eqref{inv:kernel} covers $\operatorname{Homeo}(\mathbb T)$ and has
no countable subcover.
\end{corollary}

\begin{proof}
For each $g\in\operatorname{Homeo}(\mathbb T)$, apply
Theorem~\ref{inv:main} to $H=\{g\}$. This gives a kernel $K_e$
for which $F_g$ is a preserver. Since $\partial F_g=g$, the trace
sets cover $\operatorname{Homeo}(\mathbb T)$.

Now enumerate a nonempty countable subfamily as $(K_m)_{m\ge1}$,
with repetitions if necessary. Let $N_m$ be the counting function
for $K_m$ and put $U_m(t)=1+N_m(|1-e^{it}|)$. Set $t_n=2^{-n}$.
Since $U_m(u)\to\infty$ as $u\downarrow0$ for each $m$, we may
choose $u_n$ recursively so that $u_n$ decreases strictly to zero,
$u_n<t_n$, and $U_m(u_n)\ge nU_m(t_n)$ for every $m\le n$.

Define an increasing homeomorphism $\gamma$ of $[-\pi,\pi]$ by
fixing $[0,\pi]$, setting $\gamma(-\pi)=-\pi$ and
$\gamma(-t_n)=-u_n$, and interpolating linearly between consecutive
prescribed points in $[-\pi,0)$. Then $g(e^{it})=e^{i\gamma(t)}$
defines a circle homeomorphism.

Fix $m$ and suppose that $g$ is the trace of some
$\Phi\in\mathcal P(K_m)$. Write $b_1(s)$ for the image depth of
$\Phi$ on the radius ending at $1$. The pairs $(1,e^{it_n})$ and
$(1,e^{-it_n})$ have the same first point and the same angular scale
$U_m(t_n)$. Thus the image depth in \eqref{inv:recover} is
$b_1(U_m(t_n))$ for both pairs. Since $g$ fixes $1$ and $e^{it_n}$
and sends $e^{-it_n}$ to $e^{-iu_n}$, their image scales are
$U_m(t_n)$ and $U_m(u_n)$, respectively. Applying \eqref{inv:recover}
to the two pairs gives
$U_m(t_n)\sim b_1(U_m(t_n))\sim U_m(u_n)$.
Hence $U_m(u_n)/U_m(t_n)\to1$, whereas this ratio is at least $n$
for every $n\ge m$. This contradiction shows that
$g\notin\mathcal B(K_m)$ for every $m$.
\end{proof}

\subsection{From escaping pairs to quasiisometries}

For a power kernel $K$ on the complex unit ball, $d_K(z_n,w_n)\to0$ if and only
if the complex hyperbolic distance between $z_n$ and $w_n$ tends
to zero. We use the following metric criterion in
Theorem~\ref{ball:coefficients}\textup{(A)} to show that interpolation
preservers are quasiisometries of the ball.

Let $(M,d)$ be a metric space with base point $o$. Write $|x|=d(o,x)$
and $B(o,R)=\{x\in M:|x|\le R\}$. Two sequences $(x_n)$ and $(y_n)$ form an escaping pair if
$|x_n|\to\infty$ and $|y_n|\to\infty$. We consider maps $T:M\to M$ that
preserve and reflect escape to infinity in the sense that
\begin{equation}\label{eq:metric-escape}
 |x_n|\to\infty
 \quad\Longleftrightarrow\quad
 |Tx_n|\to\infty
 \qquad\text{for every sequence }(x_n)\text{ in }M.
\end{equation}
We also assume that for every $\varepsilon>0$ there are $R,\delta>0$
such that, whenever $|x|,|y|>R$, both implications hold:
\begin{equation}\label{eq:asymptotic-uniformity}
 d(x,y)<\delta \implies d(Tx,Ty)<\varepsilon,
 \qquad
 d(Tx,Ty)<\delta \implies d(x,y)<\varepsilon.
\end{equation}

\begin{theorem}\label{thm:coarse}
Let $(M,d)$ be a proper geodesic metric space homeomorphic to $\R^m$
for some $m\ge2$. Assume that its isometry group acts transitively
on $M$.
Every map $T:M\to M$ satisfying
\eqref{eq:metric-escape} and \eqref{eq:asymptotic-uniformity} is a
quasiisometry. More precisely, there are $A\ge1$ and $B\ge0$ such
that
\[
 A^{-1}d(x,y)-B
 \le d(Tx,Ty)\le A d(x,y)+B,
 \qquad x,y\in M.
\]
Moreover, for every $\eta>0$, there is $R_\eta<\infty$ such that
\begin{equation}\label{eq:dense-at-infinity}
 |y|>R_\eta
 \quad\Longrightarrow\quad
 \operatorname{dist}(y,T(M))<\eta.
\end{equation}
\end{theorem}
\begin{proof}
By \eqref{eq:metric-escape}, $T$ maps bounded sets to bounded sets and has bounded preimages of
bounded sets. We use the following observation twice. If $F$ maps bounded sets to bounded sets and
satisfies the forward implication of \eqref{eq:asymptotic-uniformity}, then $d(Fx,Fy)\le L(1+d(x,y)/\delta)$
for some $L,\delta>0$. Indeed, use the forward implication of \eqref{eq:asymptotic-uniformity} with $\varepsilon=1$ outside a sufficiently large ball. Pairs at distance less than
$\delta$ meeting that ball lie in its bounded $\delta$-neighborhood, whose image has finite
diameter. Subdivision of a geodesic gives the estimate.

Given $|x_n|\to\infty$, choose isometries $A_n,B_n$ with $A_no=x_n$, $B_nTx_n=o$ and write
$T_n=B_nTA_n$. The affine bound for $T$ makes the $T_n$ uniformly bounded on each fixed ball. On each fixed ball and for each $\varepsilon>0$,
\eqref{eq:asymptotic-uniformity} gives $\delta>0$ and $N$ such that
$d(T_nu,T_nv)<\varepsilon$ whenever $n\ge N$ and $d(u,v)<\delta$
for points $u,v$ in that ball. Indeed, $A_n$ eventually moves the ball
outside every fixed compact set. Properness gives convergence on a countable dense set after
diagonal extraction. Finite nets and the preceding estimate then give locally uniform convergence
to a continuous $T_\infty$.

For the $\delta$ corresponding to $\varepsilon$ in the reverse implication of
\eqref{eq:asymptotic-uniformity}, $d(T_\infty u,T_\infty v)<\delta/2$ implies $d(T_nu,T_nv)<\delta$
eventually, hence $d(u,v)<\varepsilon$. Thus $T_\infty$ is injective with uniformly continuous
inverse on its image. Completeness makes the image closed, and invariance of domain makes it open
\cite[Theorem~2B.3]{Hatcher}. Connectedness gives surjectivity.

Suppose \eqref{eq:dense-at-infinity} fails for some $\eta>0$, and put
$Y=T(M)$. Fix a homeomorphism $h:M\to\R^m$. For each $n$, choose a
closed Euclidean ball $D_n$ containing $h(B(o,n))$ and put
$K_n=h^{-1}(D_n)$. Since $K_n$ is compact, we may choose $y_n$
outside $K_n$ with $\operatorname{dist}(y_n,Y)\ge\eta$.
By \eqref{eq:metric-escape}, $Y$ is unbounded. Since $m\ge2$,
$M\setminus K_n$ is path connected, so we may join $y_n$ to a point
of $Y\setminus K_n$ by a path outside $K_n$. Along this path there
is a point $q_n$ with $\operatorname{dist}(q_n,Y)=\eta/2$.
Choose $x_n$ with $d(q_n,Tx_n)<\eta$.
Then $Tx_n$ and hence $x_n$ escape. Recenter at $x_n,Tx_n$ as above.
Since $d(B_nq_n,o)<\eta$, properness gives a subsequence on which
$B_nq_n\to q$ and $T_n$ converges locally uniformly to a surjection
$T_\infty$. Choose $u$ with $T_\infty u=q$. Then
$d(q_n,T(A_nu))=d(B_nq_n,T_nu)\to0$, contradicting
$\operatorname{dist}(q_n,Y)=\eta/2$.

Choose $S:M\to M$ with
$d(TSy,y)\le\operatorname{dist}(y,T(M))+(1+|y|)^{-1}$.
By \eqref{eq:dense-at-infinity} this error is bounded and tends to zero at
infinity. Thus $S$ preserves and reflects escape by \eqref{eq:metric-escape}.
In particular $S$ maps bounded sets into bounded sets. As $|x|\to\infty$,
the reverse implication in \eqref{eq:asymptotic-uniformity} applied to
$x,STx$ gives $d(STx,x)\to0$. Both compositions are therefore at bounded
distance from the identity.

If $y_n,y'_n$ escape and $d(y_n,y'_n)\to0$, then $d(TSy_n,TSy'_n)\to0$ and the reverse implication
for $T$ gives $d(Sy_n,Sy'_n)\to0$. This is the forward implication of
\eqref{eq:asymptotic-uniformity} for $S$, by the sequential criterion. The initial observation now
bounds $d(Sy,Sy')$ affinely in $d(y,y')$. Applying this to $Tx,Tx'$ and using the bounded error of
$ST$ gives the lower affine bound for $T$. Since $d(y,TSy)$ is uniformly bounded, $T$ is coarsely surjective.
\end{proof}

\subsection{Coefficient criteria for boundary traces}

On $S$ we use the normalized Kor\'anyi distance
$D(\xi,\eta)=\bigl(|1-\ip{\xi}{\eta}|/2\bigr)^{1/2}$, which
induces the usual topology on $S$. A homeomorphism $h:S\to S$ is
quasisymmetric for $D$ if there is an increasing homeomorphism
$\omega:[0,\infty)\to[0,\infty)$ such that
$D(h\xi,h\eta)/D(h\xi,h\zeta)
\le\omega\bigl(D(\xi,\eta)/D(\xi,\zeta)\bigr)$
for all distinct $\xi,\eta,\zeta\in S$.

\begin{theorem}\label{ball:coefficients}
Let $K(z,w)=A(\ip zw)$ on $\mathbb B_d$, where
$A(v)=\sum_{n\ge0}a_nv^n$, $a_0=1$ and $a_n>0$. Suppose at
least one of the following conditions holds.
\begin{enumerate}[label=\textup{(\Alph*)}]
\item $a_n\asymp(n+1)^{\alpha-1}$ for some $\alpha>0$.
\item $(a_n)$ is nonincreasing, $\sup_{n\ge1}na_n<\infty$, and
$K$ satisfies \textup{(SC)}.
\end{enumerate}
The series $\sum_{n\ge0}a_n$ diverges if and only if every
interpolation preserver has a homeomorphic boundary trace. Under
\textup{(A)}, every preserver is a quasiisometry of complex hyperbolic
space and its trace is quasisymmetric for $D$. If $\sum_{n\ge0}a_n<\infty$,
the preservers are exactly the injections.
\end{theorem}
\begin{proof}
The equivalence between divergence of the coefficient sum and
divergence of the diagonal follows by monotone convergence.
Since $a_0=1$ and $a_1>0$, the constant function $1$ and the
coordinate functions belong to $\HH(K)$. If $f(z)=cf(w)$ for all
$f\in\HH(K)$, taking $f=1$ gives $c=1$, and taking the coordinate
functions gives $z=w$. Thus $z\sim_K w$ if and only if $z=w$.
Also $a_0=1$ gives $K(z,0)=1$. For fixed $w$, we have
$|K(z,w)|\le A(\|w\|)$.

Suppose first that $M=\sum_{n\ge0}a_n<\infty$. Since
$\sum_{n\ge0}(n+1)^{\alpha-1}=\infty$ for every $\alpha>0$,
only \textup{(B)} can hold. As $K_0=1$ and $K(z,z)\le M$, we have
$|\langle 1,u_z\rangle|^2=1/K(z,z)\ge1/M$ for every $z\in\mathbb B_d$.
Thus no infinite family of normalized kernel vectors is Bessel.
Every finite list of distinct nodes is separated, and its normalized
kernel vectors form a Bessel family. By \textup{(SC)}, the interpolating
families are precisely the finite lists of distinct nodes. Consequently,
the preservers are exactly the injections. In particular, the
homeomorphism $z\mapsto e^{i/(1-\|z\|)}z$ is a preserver. On each
radius $z=r\xi$, its phase oscillates as $r\to1$, so it has no radial
limit at any $\xi\in S$.

Suppose next that \textup{(A)} holds. For $q>0$, write
$P_q(z,w)=(1-\ip zw)^{-q}$. The coefficient of $v^n$ in
$(1-v)^{-\alpha}$ is
$\Gamma(n+\alpha)/(\Gamma(\alpha)\Gamma(n+1))
\asymp(n+1)^{\alpha-1}\asymp a_n$, where $\Gamma$ is the gamma
function. By the multinomial expansion of $K$, the monomials are
orthogonal in $\HH(K)$, and for $|\nu|=n$ we have
$\|z^\nu\|_{\HH(K)}^2=\nu!/(n!a_n)$, where
$\nu!=\nu_1!\cdots\nu_d!$. Applying the same formula to $P_\alpha$
gives $\HH(K)=\HH(P_\alpha)$ with equivalent norms. Hence their
multiplier algebras coincide as sets of functions, and the two
kernels have the same interpolating families and preservers.

Normalize the complex hyperbolic distance $\beta$ by
\begin{equation}\label{ball:distance}
 \cosh\bigl(\beta(z,w)/2\bigr)
 =\frac{|1-\ip zw|}
 {\sqrt{(1-\|z\|^2)(1-\|w\|^2)}}.
\end{equation}
For every $q>0$, we have
$|\Gamma_{P_q}(z,w)|=\cosh(\beta(z,w)/2)^{-q}$.
Thus $d_{P_q}(z_n,w_n)\to0$ if and only if $\beta(z_n,w_n)\to0$.
Since $\beta(0,z)=\log((1+\|z\|)/(1-\|z\|))$ and
$P_q(z,z)=(1-\|z\|^2)^{-q}$, both $\beta(0,z_n)\to\infty$
and $P_q(z_n,z_n)\to\infty$ are equivalent to $\|z_n\|\to1$.

Put $p=\min\{\alpha,1\}$. By \cite[Corollary~4.4]{HartzIso},
$P_p$ is a normalized irreducible complete Pick kernel, so it satisfies
\textup{(SC)} by \cite[Theorem~1.1]{AHMR}.
Every contractive multiplier $\varphi$ of $\HH(P_p)$ is also
contractive on $\HH(P_\alpha)$. Indeed, when $\alpha>p$, the
product of the positive kernel
$(1-\varphi(z)\overline{\varphi(w)})P_p(z,w)$ with the positive
kernel $P_{\alpha-p}(z,w)$ is
$(1-\varphi(z)\overline{\varphi(w)})P_\alpha(z,w)$.
Thus every multiplier interpolating family for $P_p$ is also
multiplier interpolating for $P_\alpha$.

If $\|z_n\|\to1$, then $P_p(z_n,z_n)\to\infty$.
By \cite[Proposition~5.1]{AHMR}, $(z_n)$ has a multiplier interpolating
subsequence for $P_p$, and hence for $P_\alpha$.
Every interpolating sequence for $P_\alpha$ tends to the boundary,
since no continuous multiplier can take the values $0$ and $1$
alternately on a subsequence converging in the ball. Now let $\Phi$
be a preserver for $K$, hence for $P_\alpha$. If exactly one of
$(z_n)$ and $(\Phi(z_n))$ tends to the boundary, pass to a
subsequence on which the other converges in the ball. The escaping
sequence has an interpolating subsequence, so two-sided preservation
gives an interpolating subsequence converging in the ball, a
contradiction. Thus $\|z_n\|\to1$ if and only if
$\|\Phi(z_n)\|\to1$.
By the formula for $\beta(0,z)$, this equivalence gives
\eqref{eq:metric-escape} for $\beta$ with base point $0$.

Now let $\|z_n\|,\|w_n\|\to1$. If $\beta(z_n,w_n)\ge\varepsilon$
for some $\varepsilon>0$ and all $n$, then
$|\Gamma_{P_p}(z_n,w_n)|\le\cosh(\varepsilon/2)^{-p}<1$.
Since $|P_p(z,w)|\le(1-\|w\|)^{-p}$ for each fixed $w$,
Lemma~\ref{lem:sc-diagonal} gives weak convergence to zero of the
normalized kernel vectors for $P_p$ along both sequences.
By Lemma~\ref{lem:pairs}, there are indices $n_1<n_2<\cdots$ such
that the normalized kernel vectors at
$z_{n_1},w_{n_1},z_{n_2},w_{n_2},\ldots$ form a Riesz sequence.
By \textup{(SC)}, this sequence of nodes is interpolating for $P_p$
and hence for $P_\alpha$. If instead $\beta(z_n,w_n)\to0$, then
$d_{P_\alpha}(z_n,w_n)\to0$. For every multiplier $\varphi$ of
$\HH(P_\alpha)$, we have
$|\varphi(z_n)-\varphi(w_n)|\le 2\|M_\varphi\|d_{P_\alpha}(z_n,w_n)\to0$.
Thus no subsequence of whole pairs admits the alternating data $0,1$.
If either implication in \eqref{eq:asymptotic-uniformity} failed
for $\Phi$, taking $R=n$ and $\delta=1/n$ would give escaping
sequences $(z_n),(w_n)$ for which one of $\beta(z_n,w_n)$ and
$\beta(\Phi z_n,\Phi w_n)$ tends to zero while the other stays
bounded away from zero. By \eqref{eq:metric-escape}, the image
sequences also escape. On the side with distances bounded away
from zero, the preceding argument gives an interpolating subsequence
of whole pairs. The corresponding pairs on the other side do not
admit the alternating data $0,1$, contrary to two-sided preservation.
This proves \eqref{eq:asymptotic-uniformity} for $\beta$.

Complex hyperbolic space is proper, geodesic, homogeneous under its
isometry group, and homeomorphic to $\R^{2d}$. By
Theorem~\ref{thm:coarse}, $\Phi$ is a quasiisometry.
The geodesic rays from zero are the radii, and the visual
compactification is the ordinary closed ball. For $x,y\in\mathbb B_d$,
write $(x\mid y)_0=(\beta(0,x)+\beta(0,y)-\beta(x,y))/2$.
For distinct $\xi,\eta\in S$, letting $r\uparrow1$ in
\eqref{ball:distance} gives
$(\xi\mid\eta)_0:=\lim_{r\uparrow1}(r\xi\mid r\eta)_0
=\log(2/|1-\ip{\xi}{\eta}|)$. Thus
$D(\xi,\eta)=\exp(-(\xi\mid\eta)_0/2)$ is a visual metric for
$\beta$. By \cite[Proposition~5.3]{BaloghBonk}, the boundary trace of $\Phi$
is quasisymmetric for $D$. A quasi-inverse of $\Phi$ induces the
inverse boundary map, so this trace is a homeomorphism of $S$.

Finally, suppose that \textup{(B)} holds and $\sum_{n\ge0}a_n=\infty$.
Put $M=\sup_{n\ge1}na_n$ and $H(x)=A(1-e^{-x})$ for $x\ge0$.
Since the coefficients are positive and their sum diverges, $H$
increases strictly from $1$ to infinity. Moreover,
$0<H'(x)=e^{-x}\sum_{n\ge1}na_n(1-e^{-x})^{n-1}
\le M e^{-x}\sum_{n\ge1}(1-e^{-x})^{n-1}=M$.
Thus $H$ is Lipschitz with constant $M$.

For $|v|<1$, put $u=|1-v|$. If $u\le1$, let $m=\lfloor1/u\rfloor$.
Since $|1-v^n|\le nu$, we have
$\sum_{n=1}^m a_n|1-v^n|\le umM\le M$.
Every sum of consecutive powers of $v$ has modulus at most $2/u$.
Since $(a_n)$ is nonincreasing and $a_n\le M/n$ for $n\ge1$,
summation by parts gives
$\bigl|\sum_{n>m}a_nv^n\bigr|\le 2a_{m+1}/u\le 2M$.
Thus $A(v)=\sum_{n=0}^m a_n+O(M)$. Applying the same estimate
to $1-u$ gives $A(v)=A(1-u)+O(M)=H(\log(1/u))+O(M)$.
If $u>1$, summation by parts from $n=1$ gives
$|A(v)-1|\le 2a_1/u\le 2M$. Since $H(0)=1$, writing
$\log^+t=\max\{0,\log t\}$ gives
$A(v)=H(\log^+(1/|1-v|))+O(M)$ uniformly for $|v|<1$.

For $0\le r,t<1$ and $\xi,\eta\in S$, we have
\begin{equation}\label{ball:den}
 |1-rt\ip{\xi}{\eta}|
 \asymp\max\{1-r^2,1-t^2,D(\xi,\eta)^2\}.
\end{equation}
Indeed, apply \eqref{radial:den-elementary} with $p=rt$ and
$c=\ip{\xi}{\eta}$, and use
$1-rt\asymp\max\{1-r^2,1-t^2\}$ and
$|1-\ip{\xi}{\eta}|=2D(\xi,\eta)^2$.

Set $s(r)=A(r^2)=H(\log(1/(1-r^2)))$. If $U$ denotes the maximum
in \eqref{ball:den}, then $0<U\le1$ and
$\log^+(1/|1-rt\ip{\xi}{\eta}|)=\log(1/U)+O(1)$.
The estimate for $A$ and the Lipschitz bound for $H$ therefore give
$K(r\xi,t\eta)=H(\log(1/U))+O(1)$. Since $H$ is increasing,
\begin{equation}\label{ball:coefficient-min}
 K(r\xi,t\eta)
 =\min\{s(r),s(t),H(2\log(1/D(\xi,\eta)))\}+O(1)
\end{equation}
uniformly in $r,t,\xi,\eta$. The angular term is understood as
infinite when $\xi=\eta$.

For $j\ge1$, let $x_j$ be the unique number satisfying
$H(x_j)=1+j$, and put $e_j=e^{-x_j/2}$. The Lipschitz bound
gives $x_{j+1}-x_j\ge1/M$, so $e_{j+1}/e_j\le e^{-1/(2M)}<1$.
For $0<u\le1$, we have $e_j\ge u$ if and only if
$j\le H(2\log(1/u))-1$. Hence
$N_e(u)=\lfloor H(2\log(1/u))-1\rfloor$.
It follows that the angular term in \eqref{ball:coefficient-min}
differs from $1+N_e(D(\xi,\eta))$ by less than one off the diagonal.
Since $s$ is an increasing bijection from $[0,1)$ onto $[1,\infty)$,
this gives \eqref{inv:min} with $\tau(\xi,\eta)=1+N_e(D(\xi,\eta))$.
Theorem~\ref{inv:ray} now gives the required homeomorphic boundary trace.
\end{proof}

On the disk, under \textup{(B)} with $\sum_n a_n=\infty$, set
$\delta_j=2e_j^2$. Then $N_e(D(\xi,\eta))=N_\delta(|\xi-\eta|)$
and $s(r)=1+N_\delta(1-r)+O(1)$. Since $\sim_K$ is equality,
Theorem~\ref{inv:split} gives a multiplicative section $g\mapsto S_g$
of the trace map. Every preserver $\Phi$ factors uniquely as
$\Phi=\Psi\circ S_{\partial\Phi}$ with $\Psi\in\mathcal I(K)$.

\begin{theorem}\label{ball:bijective-cp}
Let $1\le d<\infty$ and let $K(z,w)=A(\ip{z}{w})$ be a complete Pick
kernel on $\mathbb B_d$, where $A(t)=\sum_{n\ge0}a_nt^n$, $a_0=1$,
and $a_n>0$ for $n\ge1$. The series $\sum_{n\ge0}a_n$ diverges if
and only if every bijective interpolation preserver
$\Phi:\mathbb B_d\to\mathbb B_d$ has a homeomorphic boundary trace.
\end{theorem}

\begin{proof}
Since $K(z,0)=1$ for every $z$, \cite[Lemma~1.1]{AM} gives
$K(x,y)\ne0$ for all $x,y\in\mathbb B_d$. The constant function
and the coordinate functions belong to $\HH(K)$, so $K_x$ and $K_y$
are linearly independent whenever $x\ne y$. Thus $K$ is normalized
and irreducible, and \textup{(SC)} follows from
\cite[Theorem~1.1]{AHMR}. If $\sum_{n\ge0}a_n<\infty$, the finite-sum
argument in the proof of Theorem~\ref{ball:coefficients} shows that
every injection is a preserver. The homeomorphism exhibited there
therefore gives a bijective preserver without radial limits.

Now suppose that $\sum_{n\ge0}a_n=\infty$. Put $s(x)=\log K(x,x)$
and $q_x=e^{-s(x)}=1/K(x,x)$. By \cite[Lemma~2.3]{HartzIso},
$1-1/A(t)=\sum_{n\ge1}b_nt^n$ with $b_n\ge0$. Comparing linear
coefficients gives $b_1=a_1$. Define
$b(x)=(\sqrt{b_n}\,x^{\otimes n})_{n\ge1}$ in the Hilbert direct
sum $\bigoplus_{n\ge1}(\C^d)^{\otimes n}$. The coefficient identity
gives $\ip{b(x)}{b(y)}=1-1/K(x,y)$ and $\|b(x)\|^2=1-q_x$.
Suppose that $d_K(x,y)\le\tfrac12$. Then
$|\Gamma_K(x,y)|\ge\sqrt{3}/2$, so
$1/|K(x,y)|=\sqrt{q_xq_y}/|\Gamma_K(x,y)|
\le(2/\sqrt{3})\sqrt{q_xq_y}$. Expanding the squared norm gives
$q_x+q_y+\|b(x)-b(y)\|^2=2\Rea(1/K(x,y))$.
In particular, $q_x+q_y\le(4/\sqrt{3})\sqrt{q_xq_y}$, which implies
$q_x/3\le q_y\le3q_x$. The same estimate gives
$\|b(x)-b(y)\|^2\le4q_x$. Since the first component of $b(x)$ is
$\sqrt{a_1}\,x$, we obtain
\begin{equation}\label{ball:cp-step}
 d_K(x,y)\le\tfrac12\quad\Longrightarrow\quad
 |s(x)-s(y)|\le\log 3,\qquad
 \|x-y\|\le\frac{2}{\sqrt{a_1}}e^{-s(x)/2}.
\end{equation}

Let $\Phi$ be a bijective interpolation preserver. Then $\Phi^{-1}$
is also a preserver. Fix $T\in\{\Phi,\Phi^{-1}\}$. Since $s(x)\to\infty$
exactly when $\|x\|\to1$, Corollary~\ref{thm:preserver} shows that
$T$ preserves and reflects escape. By part~\textup{(iii)} of the same
corollary, there exist $S_0,\eta>0$ such that $d_K(Tx,Ty)\le\tfrac12$
whenever $s(x),s(y)\ge S_0$ and $d_K(x,y)<\eta$. Indeed, otherwise
we could choose $x_n,y_n$ with $s(x_n),s(y_n)\ge n$ and
$d_K(x_n,y_n)<1/n$, yet $d_K(Tx_n,Ty_n)>\tfrac12$ for every $n$.

For $t\ge0$, let $r_t\in[0,1)$ be the unique radius satisfying
$A(r_t^2)=e^t$. If $t\le u$, then $r_t\le r_u$, so positivity of
the coefficients gives $A(r_t r_u)\ge A(r_t^2)=e^t$. Hence
$d_K(r_t\xi,r_u\xi)^2=1-e^{-(t+u)}A(r_t r_u)^2\le 1-e^{-(u-t)}$
for every $\xi\in\partial\mathbb B_d$.

Choose $\delta>0$ such that $1-e^{-\delta}<\eta^2$. Whenever
$S_0\le t\le u\le t+\delta$, we have $d_K(r_t\xi,r_u\xi)<\eta$
and therefore $d_K(T(r_t\xi),T(r_u\xi))\le\tfrac12$.
By \eqref{ball:cp-step}, the two image depths differ by at most
$\log 3$. Since $T$ reflects escape, $\sup_{s(x)\le S_0}s(Tx)<\infty$.
For $t>S_0$, divide $[S_0,t]$ into $\lceil(t-S_0)/\delta\rceil$
equal subintervals. Summing the depth increments along each radius
gives $s(Tx)\le C_T(1+s(x))$ for all $x\in\mathbb B_d$.
Applying this upper bound to $T^{-1}$ at $Tx$ yields
$s(x)\le C_{T^{-1}}(1+s(Tx))$. Thus, after adjusting constants,
\begin{equation}\label{ball:cp-depth}
 c_Ts(x)-C_T\le s(Tx)\le C_T(1+s(x)),\qquad c_T>0.
\end{equation}

For $S_0\le t\le u\le t+\delta$, applying \eqref{ball:cp-step} to
the image points and using the lower bound in \eqref{ball:cp-depth}
gives $\|T(r_t\xi)-T(r_u\xi)\|\le C'_T e^{-c_Tt/2}$ uniformly in
$\xi$. For arbitrary $u\ge t\ge S_0$, subdivide $[t,u]$ at the
points $t+j\delta$, with a final step of length at most $\delta$.
Summing the step estimates gives a geometric bound with ratio
$e^{-c_T\delta/2}<1$, so
$\|T(r_t\xi)-T(r_u\xi)\|\le C''_T e^{-c_Tt/2}$.
Thus $T(r_t\xi)$ converges as $t\to\infty$ to a limit $h_T(\xi)$,
uniformly in $\xi$. Since $T$ preserves escape, $\|h_T(\xi)\|=1$
for every $\xi\in\partial\mathbb B_d$.

To prove continuity of $h_T$, let $\varepsilon>0$ and choose $t\ge S_0$
so large that $(2C''_T+C'_T)e^{-c_Tt/2}<\varepsilon$. At this fixed
radius, continuity of $K$ and compactness of $\partial\mathbb B_d$
give $d_K(r_t\xi,r_t\zeta)<\eta$ whenever $\|\xi-\zeta\|$ is
sufficiently small. The image points then have kernel distance at
most $\tfrac12$, so \eqref{ball:cp-step} and \eqref{ball:cp-depth}
give $\|T(r_t\xi)-T(r_t\zeta)\|\le C'_T e^{-c_Tt/2}$. By the
uniform radial estimate, each image point lies within
$C''_T e^{-c_Tt/2}$ of its radial limit. The triangle inequality
therefore gives $\|h_T(\xi)-h_T(\zeta)\|<\varepsilon$.

Finally, let $x_n\to\xi\in\partial\mathbb B_d$. For all sufficiently
large $n$, write $x_n=r_{t_n}\xi_n$, where $t_n=s(x_n)$ and
$\xi_n=x_n/\|x_n\|$. Then $t_n\to\infty$ and $\xi_n\to\xi$.
Uniform radial convergence gives $\|T(x_n)-h_T(\xi_n)\|\to0$,
while continuity of $h_T$ gives $h_T(\xi_n)\to h_T(\xi)$.
Thus $T(x_n)\to h_T(\xi)$, so $h_T$ is the boundary trace of $T$.

Taking boundary limits in
$\Phi^{-1}\circ\Phi=\Phi\circ\Phi^{-1}=\mathrm{id}$ gives
$h_{\Phi^{-1}}\circ h_\Phi=h_\Phi\circ h_{\Phi^{-1}}=\mathrm{id}$
on $\partial\mathbb B_d$. Hence $h_\Phi$ and $h_{\Phi^{-1}}$ are
inverse homeomorphisms.
\end{proof}

The kernels $K_e$ in \eqref{inv:kernel} satisfy \textup{(B)} of
Theorem~\ref{ball:coefficients}. Their coefficients
$a_n=\sum_j e_j(1-e_j)^n$ decrease for $n\ge1$, and
$e_{j+1}\le e_j/4$ gives
\[
 a_n\le \frac43\sum_j\int_{e_{j+1}}^{e_j}(1-t)^n\,dt
 \le \frac{4}{3(n+1)}.
\]
Moreover, $\sum_{n\ge1}a_n=\sum_j(1-e_j)=\infty$.
Thus, by Theorem~\ref{inv:main}, every circle homeomorphism is the
trace of a preserver for some kernel satisfying \textup{(B)} with
divergent coefficient sum.

\section{Boundary traces and factorizations in classical spaces}
\label{disk:classical-disk}

Write $\mathcal P(K)$ for the preserver monoid, $\mathcal B(K)$ for its
boundary traces, and $\mathcal I(K)$ for the preservers with identity
trace, as in Section~\ref{sec:radial}.

\begin{theorem}\label{classical:factorization}
On the disk let $K$ be the Hardy kernel, a power kernel
$K_\alpha(z,w)=(1-z\bar w)^{-\alpha}$ with $0<\alpha<1$, or the
Dirichlet kernel. On $\mathbb B_d$, $2\le d<\infty$, let $K$ be the
Drury--Arveson kernel. Each $h\in\mathcal B(K)$ has a homeomorphic
preserver $S_h$ with trace $h$. Once $S_h$ is fixed, every preserver
$\Phi$ with trace $h$ has the unique factorization
\[
 \Phi=\Psi\circ S_h,\qquad \Psi=\Phi\circ S_h^{-1}\in\mathcal I(K).
\]
The identity-trace factor is characterized as follows.
\begin{enumerate}
\item For the Hardy, power, and Drury--Arveson kernels, $\mathcal I(K)$
consists of the injections $\Psi$ with $\sup_z\beta(\Psi z,z)<\infty$
such that, for all $z_n,w_n$ with $\|z_n\|,\|w_n\|\to1$,
$\beta(z_n,w_n)\to0$ if and only if $\beta(\Psi z_n,\Psi w_n)\to0$.
\item For the Dirichlet kernel, $\mathcal I(K)$ consists of the
injections $\Psi$ taking compact subdisks into relatively compact
subsets of $\D$ and satisfying
\begin{equation}\label{disk:dirichlet-id}
 \frac{\beta(\Psi z,z)}{\log\frac{e}{1-|z|^2}}\to0
 \qquad\text{as }|z|\to1.
\end{equation}
\end{enumerate}
In all three disk models one may take $S_h$ to be the arc extension
of Section~\ref{sec:radial}. This choice gives
$\mathcal P(K)^\times\simeq\mathcal I(K)^\times\rtimes\mathcal B(K)$,
where $h$ acts by conjugation with $S_h$.
\end{theorem}

The proofs below also identify the trace class $\mathcal B(K)$ in each
case (Theorems~\ref{thm:hardy}, \ref{disk:power-functions},
\ref{disk:dirichlet}, and~\ref{ball:sphere}).

Let $K$ and $L$ be normalized irreducible complete Pick kernels on $X$
and $Y$, respectively, and let $\Phi:X\to Y$. By
\eqref{eq:representation},
\[
 R_K(x,y):=\Rea\Gamma_K(x,y)
 =\frac{\Rea K(x,y)}{\sqrt{K(x,x)K(y,y)}}>0.
\]
For a finite list $\mathbf x=(x_1,\ldots,x_N)\in X^N$ and weights
$\mathbf c=(c_1,\ldots,c_N)\in[0,\infty)^N$, define
$\EE_K(\mathbf x;\mathbf c)=\sum_{i,j=1}^N c_i c_j R_K(x_i,x_j)$.
Define $\EE_L$ analogously and write
$\Phi\mathbf x=(\Phi x_1,\ldots,\Phi x_N)$.
For the Drury--Arveson kernel, a related real-part criterion for
Carleson embeddings appears in \cite[Proposition~27]{ARSDA}.

\begin{proposition}\label{prop:energy}
The upper estimate in \eqref{eq:two-sided} holds if and only if there
is a constant $C>0$ such that
$\EE_L(\Phi\mathbf x;\mathbf c)\le C\EE_K(\mathbf x;\mathbf c)$
for every finite list $\mathbf x$ and every nonnegative weight vector
$\mathbf c$.
\end{proposition}

\begin{proof}
Fix a finite list $\mathbf x$ and let $G_K=[\Gamma_K(x_i,x_j)]$ and
$G_L=[\Gamma_L(\Phi x_i,\Phi x_j)]$. For either Gram matrix $G$ and
$D=\operatorname{diag}(\sqrt{a_i})$, the corresponding weighted
projection sum has norm $\|DGD\|$. The matrix $DGD$ and its complex
conjugate are positive semidefinite with equal norm, so the norm of
their average $D(\Rea G)D$ is comparable to $\|DGD\|$, with absolute
comparison constants. Here $\Rea G$ denotes the entrywise real part.

Put $A=\Rea G_K$ and $B=\Rea G_L$. Both have strictly positive entries,
and the two energies are $c^TAc$ and $c^TBc$, respectively, where
$c=(c_i)$ is the column vector of weights. Suppose
$\|DBD\|\le C\|DAD\|$ for every positive diagonal $D$. Given $c_i>0$,
choose $D_{ii}=\sqrt{c_i/(Ac)_i}$ and put $v=D^{-1}c$. Then $DADv=v$
with $v>0$, so $\|DAD\|=1$ by the Perron--Frobenius theorem. Hence
$c^TBc=v^TDBDv\le C\|v\|^2=Cc^TAc$. Continuity gives the same
inequality for every $c\ge0$.

Conversely, suppose $c^TBc\le Cc^TAc$ for every $c\ge0$. For a
positive diagonal $D$, let $v$ be a positive unit Perron vector of
$DBD$. Taking $c=Dv$ gives
$\|DBD\|=v^TDBDv\le C v^TDADv\le C\|DAD\|$.
Continuity extends this bound to diagonal matrices with nonnegative
entries.
\end{proof}

\subsection{The Hardy space}

For the Hardy kernel $K(z,w)=(1-z\bar w)^{-1}$ on $\D$, the kernel
distance is the pseudohyperbolic distance
\[
 d_K(z,w)=\rho(z,w)
 =\left|\frac{z-w}{1-z\bar w}\right|
 =\tanh\bigl(\beta(z,w)/2\bigr),
\]
where $\beta$ is the hyperbolic distance in \eqref{ball:distance}.

We use normalized arc length on $\mathbb T$ and Lebesgue length on $\R$.
A homeomorphism of $\mathbb T$ or $\R$ is quasisymmetric if the images
of adjacent arcs or intervals of equal length have uniformly comparable
lengths. It is strongly quasisymmetric if it is locally absolutely
continuous and $|h'|\in A_\infty$, with the derivative taken in angular
coordinates on $\mathbb T$. Equivalently, there are constants $C,\delta>0$ such that
$|h(E)|/|h(I)|\le C\bigl(|E|/|I|\bigr)^\delta$ for every arc or
bounded interval $I$ of positive length and every Borel set $E\subset I$. The inverse of a strongly quasisymmetric
homeomorphism is strongly quasisymmetric.

For a circle homeomorphism $h$, choose $\xi_0\in\mathbb T$ and Cayley
maps $C_1,C_2$ from $\D$ onto the upper half-plane whose boundary
values satisfy $C_1(\xi_0)=C_2(h(\xi_0))=\infty$. We call such a pair
normalized for $h$. Write $\widetilde h=C_2\circ h\circ C_1^{-1}$
for the induced homeomorphism of $\R$.

\begin{lemma}\label{disk:cayley-strong}
Let $h$ be a quasisymmetric circle homeomorphism. For any such choice
of $C_1,C_2$, the map $h$ is strongly quasisymmetric on $\mathbb T$
if and only if $\widetilde h$ is strongly quasisymmetric on $\R$.
\end{lemma}

\begin{proof}
After a reflection if necessary, assume that $h$ preserves orientation.
On both $\mathbb T$ and $\R$, strong quasisymmetry is characterized by
bounded invertibility of the pullback on $\mathrm{BMO}$ modulo constants
\cite{FHS,Jones}. The pullbacks by $C_1$ and $C_2$ identify these
$\mathrm{BMO}$ spaces \cite[Ch.~VI, Corollary~1.3]{Garnett}, so the
pullback by $h$ is boundedly invertible if and only if the pullback by
$\widetilde h$ is.
\end{proof}

When working on $\R$, we write $h$ for $\widetilde h$.

\begin{lemma}\label{lem:hardy-displacement}
Let $P_\alpha(z,w)=(1-\ip zw)^{-\alpha}$ on $\mathbb B_d$, where
$0<\alpha\le1$. Suppose that $T,U:\mathbb B_d\to\mathbb B_d$ are
injective and both satisfy the condition on escaping pairs in
Corollary~\ref{thm:preserver}\textup{(iii)} for $K=L=P_\alpha$.
If $\sup_z\beta(Tz,Uz)<\infty$, then $T$ is an interpolation
preserver for $P_\alpha$ if and only if $U$ is.
\end{lemma}

\begin{proof}
Write $P=P_\alpha$ and $M=\sup_z\beta(Tz,Uz)$. In each variable
$\Rea P$ is positive harmonic on every complex geodesic disk.
Applying Harnack's inequality \cite[Ch.~I, Exercise~4(i)]{Garnett}
in the two variables successively gives
$\Rea P(Tz,Tw)\asymp_M\Rea P(Uz,Uw)$ uniformly in $z,w$.
Taking $w=z$ also compares the diagonal values, so the same estimate
holds for $\Rea\Gamma_P$. Summing against nonnegative weights gives
$\EE_P(T\mathbf x;\mathbf c)\asymp_M\EE_P(U\mathbf x;\mathbf c)$.
By Proposition~\ref{prop:energy}, the projection comparison
\eqref{eq:two-sided} therefore holds for $T$ if and only if it holds
for $U$. Corollary~\ref{thm:preserver} now gives the conclusion.
\end{proof}

For a map $\Phi:\D\to\D$, consider the condition
\begin{equation}\label{eq:hardy-pairs}
 \rho(z_n,w_n)\to0
 \quad\Longleftrightarrow\quad
 \rho(\Phi z_n,\Phi w_n)\to0
\end{equation}
for all sequences $(z_n)$ and $(w_n)$ with $|z_n|,|w_n|\to1$.

Let $K_\alpha(z,w)=(1-z\bar w)^{-\alpha}$ on $\D$, where
$0<\alpha\le1$. Since $d_{K_\alpha}^2=1-(1-\rho^2)^\alpha$,
\eqref{eq:hardy-pairs} is precisely the condition on escaping pairs
in Corollary~\ref{thm:preserver}\textup{(iii)}. Thus every
$K_\alpha$ preserver $\Phi$ is injective and satisfies
\eqref{eq:hardy-pairs}. By Theorem~\ref{ball:coefficients}\textup{(A)},
it is also a quasiisometry with quasisymmetric trace $h$.

Choose a quasiconformal extension $F$ of $h$, allowing a reflection
if necessary \cite{BA}. Quasiconformal distortion gives uniform
continuity of $F$ and $F^{-1}$ in $\rho$, so $F$ satisfies
\eqref{eq:hardy-pairs}. As a disk homeomorphism, $F$ also preserves
and reflects escape. Hence $F$ is a quasiisometry by
Theorem~\ref{thm:coarse}. Since $F$ and $\Phi$ have the same trace,
$\sup_{z\in\D}\beta(\Phi z,Fz)<\infty$ by \cite[Fact~1.4]{BH}.

Conversely, let $\Phi$ be an injection satisfying \eqref{eq:hardy-pairs}
at bounded hyperbolic distance from a quasiconformal disk homeomorphism
$F$. By Lemma~\ref{lem:hardy-displacement}, $\Phi$ is a $K_\alpha$
preserver if and only if $F$ is.

\begin{theorem}\label{thm:hardy}
A map $\Phi:\D\to\D$ preserves Hardy multiplier interpolation in both directions if and only if the following conditions hold.
\begin{enumerate}
\item $\Phi$ is injective and satisfies \eqref{eq:hardy-pairs}.
\item There is a quasiconformal disk homeomorphism $F$ of either
orientation with strongly quasisymmetric boundary map such that
$\sup_{z\in\D}\beta(\Phi z,Fz)<\infty$.
\end{enumerate}
Every preserver has a boundary trace, and the realizable traces are exactly the strongly quasisymmetric circle homeomorphisms of either orientation.
\end{theorem}
\begin{proof}
The preceding reduction leaves the quasiconformal case. On the upper
half-plane, the theorem of Gonz\'alez and Nicolau \cite[p.~284]{GN}
characterizes forward preservation by strong quasisymmetry of the trace
(see also \cite{AZ} for sufficiency). Apply it to $F$ and $F^{-1}$
and use Lemma~\ref{disk:cayley-strong}. Reflection covers the other orientation.
\end{proof}

\begin{proof}[Proof of Theorem~\ref{classical:factorization} in the Hardy case]
We first record a property of the arc extension that also applies to
the power kernels. For any circle quasisymmetry $h$, the map $S_h$ is
a homeomorphism of the closed disk and satisfies \eqref{eq:hardy-pairs}.
Indeed, for shrinking arcs $I_z,I_w$, the identity
$\sinh(\beta(z,w)/2)=|z-w|/\sqrt{(1-|z|^2)(1-|w|^2)}$ shows that
$\beta(z,w)\to0$ exactly when corresponding endpoints differ by
$o(|I_z|)$ in local angular coordinates. Quasisymmetry, with the
opposite endpoint as reference, carries these displacements to
$o(|h(I_z)|)$. Applying this to $h^{-1}$ gives the converse.
By Theorem~\ref{thm:coarse} and \cite[Fact~1.4]{BH}, $S_h$ is
therefore at bounded distance from any quasiconformal extension of $h$.

For a Hardy trace $h$, Theorem~\ref{thm:hardy} now gives preservation
by $S_h$. For $h=\mathrm{id}$, the reduction preceding that theorem
allows us to take the identity as quasiconformal representative. This
gives the stated description of $\mathcal I(K)$, since $\rho\to0$ is
equivalent to $\beta\to0$. Equation~\eqref{eq:trace-factor} gives the
unique factorization.

The same group argument applies to each disk kernel once its arc
extensions are known to be preservers. Their inverses are
$S_h^{-1}=S_{h^{-1}}$, and $S_f\circ S_h=S_{f\circ h}$. Thus the
realizable traces form a group and $h\mapsto S_h$ splits the trace
homomorphism on the bijective preservers, whose kernel is
$\mathcal I(K)^\times$.
\end{proof}

\subsection{The analytic Besov spaces with power kernels}

Fix $0<\alpha<1$. Multiplier interpolation for $K_\alpha$ is
characterized by separation and a Carleson measure condition
\cite[Theorem~1]{ABP}. To characterize its preservers, we use the
following energy on boundary intervals. For bounded closed intervals
$I,J\subset\R$ of positive length, let $I\vee J$ be the smallest
interval containing both. Given a finite family $\mathcal I=(I_j)_{j=1}^N$
and weights $c_j\ge0$, put
\begin{equation}\label{disk:interval-energy}
 \Xi_\alpha(I,J)=\left(\frac{\sqrt{|I||J|}}{|I\vee J|}\right)^\alpha,
 \qquad
 E_\alpha(\mathcal I;c)=\sum_{i,j=1}^N c_i c_j\Xi_\alpha(I_i,I_j).
\end{equation}
For a homeomorphism $h$ of $\R$, write
$h\mathcal I=(h(I_j))_{j=1}^N$.

\begin{theorem}\label{disk:power-energy}\label{disk:power-arbitrary}
Fix $0<\alpha<1$.
\begin{enumerate}
\item A quasiconformal extension of a quasisymmetric boundary
homeomorphism $h$ preserves $K_\alpha$ multiplier interpolation in both
directions if and only if
\begin{equation}\label{disk:power-boundary}
 E_\alpha(h\mathcal I;c)\asymp E_\alpha(\mathcal I;c)
\end{equation}
for every finite family $\mathcal I=(I_j)_{j=1}^N$ of intervals of
positive length and every $c\in[0,\infty)^N$, with constants independent
of $N$, $\mathcal I$, and $c$.
\item A map $\Phi:\D\to\D$ preserves $K_\alpha$ interpolation in both
directions if and only if it is injective, satisfies
\eqref{eq:hardy-pairs}, and is at bounded hyperbolic distance from a
quasiconformal disk homeomorphism, of either orientation, whose boundary map
satisfies \eqref{disk:power-boundary}.
\end{enumerate}
\end{theorem}
\begin{proof}
For $I=[a,b]$, put $z_I=(a+b)/2+i(b-a)/2$. Every point of the upper
half-plane is uniquely of this form. After a Cayley map and a change
of phase, the normalized Gram entries are
\[
 G_\alpha(z,w)=
 \left(\frac{2i\sqrt{\operatorname{Im}z\operatorname{Im}w}}
 {z-\overline w}\right)^\alpha,
\]
with the principal branch of the power. The factor inside the power
has positive real part, and $|z_I-\overline{z_J}|\asymp|I\vee J|$.
Since $\alpha<1$, it follows that
$\Rea G_\alpha(z_I,z_J)\asymp_\alpha |G_\alpha(z_I,z_J)|
\asymp_\alpha\Xi_\alpha(I,J)$.

The induced map $h$ on $\R$ is quasisymmetric \cite{BA}. Its interval
extension $T_h z_I=z_{h(I)}$ is a half-plane homeomorphism with inverse
$T_{h^{-1}}$ and boundary trace $h$. Indeed, $z_I$ approaches a finite
boundary point precisely when both endpoints approach it, and $z_I$
tends to infinity precisely when $\max_{x\in I}|x|\to\infty$.

For $I=[a,b]$ and $J=[a',b']$, put
$\varepsilon=\max\{|a'-a|,|b'-b|\}/(b-a)$. The hyperbolic distance
formula gives $\beta(z_I,z_J)\to0$ exactly when $\varepsilon\to0$.
Let $\eta$ be a distortion function for $h$. Applying quasisymmetry
to the triples $(a,a',b)$ and $(b,b',a)$ gives
\[
 \frac{\max\{|h(a')-h(a)|,|h(b')-h(b)|\}}{|h(b)-h(a)|}
 \le \eta(\varepsilon).
\]
Since $|h(b)-h(a)|=|h(I)|$ and $\eta(\varepsilon)\to0$ as
$\varepsilon\to0$, the same distance formula gives
$\beta(z_{h(I)},z_{h(J)})\to0$. Applying this to $h^{-1}$ gives
the converse. The interval extension also preserves and reflects
escape, so Theorem~\ref{thm:coarse} makes $T_h$ a quasiisometry.
It is therefore at bounded distance from any quasiconformal extension
of $h$ by \cite[Fact~1.4]{BH}.

Changing phases preserves the kernel projections. The comparison
$\Rea G_\alpha(z_I,z_J)\asymp_\alpha\Xi_\alpha(I,J)$ and the proof of
Proposition~\ref{prop:energy} thus identify \eqref{disk:power-boundary}
with the two-sided weighted projection comparison for $T_h$.
By the endpoint test and Corollary~\ref{thm:preserver}, this is
equivalent to preservation by $T_h$. Lemma~\ref{lem:hardy-displacement}
transfers preservation to any quasiconformal extension of $h$.
This proves \textup{(i)} for every choice of normalized Cayley maps.
The reduction preceding Theorem~\ref{thm:hardy} gives \textup{(ii)}.
\end{proof}

\begin{proof}[Proof of Theorem~\ref{classical:factorization} for the power kernels]
Let $h$ be a $K_\alpha$ trace. The arc extension $S_h$ satisfies
\eqref{eq:hardy-pairs} and is at bounded distance from a quasiconformal
extension of $h$, as shown in the Hardy case. Hence
Theorem~\ref{disk:power-energy} gives preservation by $S_h$.
For $h=\mathrm{id}$ we may take the identity as quasiconformal
representative, giving the same identity-trace class as for Hardy.
Equation~\eqref{eq:trace-factor} and the arc composition law give
the factorization and the splitting.
\end{proof}

We next express the interval condition in terms of boundary functions.
Put $p=2/(2-\alpha)$ and define, for $f\ge0$ on the real line,
\[
 \mathcal R_\alpha(f)=
 \iint_{\mathbb R^2}\frac{f(x)f(y)}{|x-y|^\alpha}\,dx\,dy,\qquad
 b_I=|I|^{-1/p}{\bf1}_I .
\]
The Hardy--Littlewood--Sobolev inequality gives $\mathcal R_\alpha(f)\lesssim_\alpha\|f\|_p^2$ \cite{Lieb}. We use the interval comparison
\begin{equation}\label{disk:pb-atoms}
 \mathcal R_\alpha\!\left(\sum_i c_i b_{I_i}\right)
 \asymp_\alpha E_\alpha(\{I_i\};c).
\end{equation}
To see this, put $L=\max\{|I|,|J|\}$ and $d=\operatorname{dist}(I,J)$.
The average of $|x-y|^{-\alpha}$ over $I\times J$ is at least
$|I\vee J|^{-\alpha}$. Integrating first over the longer interval
bounds the average by $C_\alpha L^{-\alpha}$, and for $d>0$ it is
also bounded by $d^{-\alpha}$. Since $|I\vee J|\asymp\max\{L,d\}$,
the average is comparable to $|I\vee J|^{-\alpha}$. Expanding the
Riesz energy and using $1-1/p=\alpha/2$ gives \eqref{disk:pb-atoms}.

\begin{theorem}\label{disk:power-strong}
Fix $0<\alpha<1$ and let $h:\R\to\R$ be a quasisymmetric homeomorphism. Suppose there is a constant $C$ such that, for every finite family of bounded intervals of positive length and every nonnegative coefficient vector $c$,
\[
 E_\alpha(\{h(I_i)\};c)\le C E_\alpha(\{I_i\};c).
\]
There are $C_0,\eta>0$ such that
$|h(E)|/|h(J)|\le C_0\bigl(|E|/|J|\bigr)^\eta$
for every bounded interval $J$ of positive length and every Borel set
$E\subset J$. In particular $h$ is strongly quasisymmetric.
\end{theorem}
\begin{proof}
By reflection and positive affine changes we may take $h$ increasing and
$J=h(J)=[0,1]$. The H\"older bound for normalized quasisymmetries
\cite[Theorem~3.14]{TV} gives $|h(J')|\le C_1|J'|^d$ for all
subintervals $J'\subset J$, with $d>0$ and $C_1$ independent of $J$.

First let $E$ be a finite union of intervals $I_i$ with disjoint interiors. The case $|E|=0$ is immediate. Otherwise put $\epsilon=|E|$, $H=|h(E)|$, and $c_i=|h(I_i)|^{1/p}$. The sums corresponding to the intervals $I_i$ and $h(I_i)$ in \eqref{disk:pb-atoms} are
\[
 f=\sum_i \left(\frac{|h(I_i)|}{|I_i|}\right)^{1/p}{\bf1}_{I_i},
 \qquad g={\bf1}_{h(E)} .
\]
We have $\|f\|_p^p=H\le1$ and $\|f\|_1\le\epsilon^{1-1/p}$. Since the support of $g$ has diameter at most one, the energy inequality gives $H^2\le\mathcal R_\alpha(g)\lesssim\mathcal R_\alpha(f)$.

Fix $0<\epsilon\le\delta\le1$. For $|x-y|>\delta$ the contribution to $\mathcal R_\alpha(f)$ is at most $(\epsilon/\delta)^\alpha$. Partition the line into cells $Q$ of length $\delta$ and let $3Q$ denote the interval with the same center and three times the length. The contribution from $|x-y|\le\delta$ is at most
\[
 \sum_Q \mathcal R_\alpha(f{\bf1}_{3Q})
 \lesssim_\alpha\sum_Q\left(\int_{3Q} f^p\right)^{2/p}.
\]
Every $I_i$ meeting $3Q$ lies in $5Q$, because $|I_i|\le\epsilon$. Thus $\int_{3Q} f^p\le|h(5Q\cap J)|\lesssim\delta^d$. The intervals $3Q$ have bounded overlap, so the last sum is $O(\delta^{d(2/p-1)})$. Taking $\delta=\sqrt\epsilon$ gives the assertion with $\eta=\tfrac14\min\{\alpha,d(1-\alpha)\}>0$. Countable disjoint unions give the estimate for relatively open subsets of $J$. Outer regularity of length gives it for Borel subsets. This estimate implies absolute continuity of the Stieltjes measure of $h$ and is its $A_\infty$ power estimate.
\end{proof}

\begin{theorem}\label{disk:power-functions}
Let $0<\alpha<1$ and $p=2/(2-\alpha)$. A circle homeomorphism $h$ is the
trace of a $K_\alpha$ preserver if and only if it is strongly quasisymmetric
and the induced homeomorphism of $\R$ satisfies
\[
 \mathcal R_\alpha(U_h f)\asymp\mathcal R_\alpha(f)
 \qquad\text{for every nonnegative } f\in L^p(\R),
\]
where $(U_h f)(h(x))=f(x)|h'(x)|^{-1/p}$ for almost every $x\in\R$.
\end{theorem}
\begin{proof}
We may assume that $h$ is increasing. Indeed, postcomposition with
$\sigma(x)=-x$ preserves interval energies, and
$U_{\sigma\circ h}f=(U_hf)\circ\sigma$ has the same Riesz energy as $U_hf$.
By Theorems~\ref{disk:power-arbitrary} and~\ref{disk:power-strong} and
Lemma~\ref{disk:cayley-strong}, the two-sided interval comparison for the quasisymmetry $h$ implies
strong quasisymmetry. Thus $h,h^{-1}$ are locally absolutely continuous, and $U_h$ is an $L^p$
isometry with inverse $U_{h^{-1}}$. For $0\le f\in C_c(\mathbb R)$ and each dyadic interval $I$ of length $2^{-n}$,
let $f_I$ be the value of $f$ at the midpoint of $I$. Summing over these intervals,
put $f_n=\sum_I f_I{\bf1}_I$ and $g_n=\sum_I f_I(|I|/|h(I)|)^{1/p}{\bf1}_{h(I)}$. By
\eqref{disk:pb-atoms} and the interval comparison, $\mathcal R_\alpha(g_n)\lesssim\mathcal
R_\alpha(f_n)$. Differentiability of $h$ and its preservation of null sets give $g_n\to U_hf$ a.e.
Fatou's lemma on $\mathbb R^2$ and the Hardy--Littlewood--Sobolev continuity estimate in $L^p$ yield
$\mathcal R_\alpha(U_h f)\lesssim\mathcal R_\alpha(f)$. Density extends this inequality to all
$f\ge0$ in $L^p$. Applying it to $h^{-1}$ gives the reverse bound.

Conversely, Lemma~\ref{disk:cayley-strong} gives $w=h'\in A_\infty$ on $\R$.
Put $\gamma=1-1/p=\alpha/2$ and denote the interval average by $\langle\cdot\rangle_I$.
Write $m=\langle w\rangle_I$ and $E=\{x\in I:w(x)\ge m/2\}$. Since
$\int_E w\ge \tfrac12\int_I w$, the $A_\infty$ estimate gives
$|E|\gtrsim |I|$. Integrating $w^\gamma$ over $E$ gives
$\langle w^\gamma\rangle_I\gtrsim m^\gamma$, and concavity gives
the reverse bound.
Consequently $U_h b_I$ has support in $h(I)$ and mass comparable to $|h(I)|^{\alpha/2}$. For each pair $I,J$, the Riesz interaction of $U_hb_I$ and $U_hb_J$ is bounded below by the product of their masses times $|h(I)\vee h(J)|^{-\alpha}$. Thus
\[
 E_\alpha(\{h(I_i)\};c)
 \lesssim \mathcal R_\alpha\!\left(U_h\sum_i c_i b_{I_i}\right)
 \lesssim \mathcal R_\alpha\!\left(\sum_i c_i b_{I_i}\right)
 \asymp E_\alpha(\{I_i\};c).
\]
Apply the same proof to $h^{-1}$, which satisfies the same Riesz energy inequality by invertibility of $U_h$, to obtain the reverse comparison.
\end{proof}

The interval criterion also orders the preserver classes by exponent.

\begin{theorem}\label{disk:power-monotone}
Let $0<\alpha<\beta<1$. Every $K_\alpha$ interpolation preserver
is a $K_\beta$ interpolation preserver.
\end{theorem}
\begin{proof}
Let $\Phi$ be a $K_\alpha$ preserver and let $h$ denote its boundary trace
in normalized half-plane coordinates.
For a fixed interval family write $A_{ij}=\Xi_\alpha(I_i,I_j)$ and
$B_{ij}=\Xi_\alpha(h(I_i),h(I_j))$. Write $X\preceq_+Y$ if
$c^TXc\le c^TYc$ for every $c\ge0$. For $\lambda>0$ we have
\[
 \Xi_\lambda(I,J)=\lambda(\lambda+1)
 \int_{a<b}
 \frac{v_I(a,b)v_J(a,b)}{(b-a)^{2+\lambda}}\,da\,db,\qquad
 v_I(a,b)=|I|^{\lambda/2}{\bf1}_{I\subset[a,b]} .
\]
Indeed, the integral runs over the intervals containing $I\vee J$.
Integration in $b$ and then in $a$ gives the formula.

Let $t=\beta/\alpha>1$ and suppose $B\preceq_+ C A$. Apply this inequality with coefficients $c_i v_{h(I_i)}(a,b)$ and integrate with $\lambda=\beta-\alpha$. The factorization gives
\[
 \sum_{i,j}c_i c_j B_{ij}^t
 \le C\sum_{i,j}c_i c_j A_{ij} B_{ij}^{t-1}
 \le C\left(\sum_{i,j}c_i c_j A_{ij}^t\right)^{1/t}
       \left(\sum_{i,j}c_i c_j B_{ij}^t\right)^{1-1/t}.
\]
H\"older's inequality gives the last bound. Rearranging gives the
upper $\beta$-energy comparison with constant $C^t$, including the
trivial case $c=0$. Interchanging $A$ and $B$ gives the lower bound.
All other conditions in Theorem~\ref{disk:power-arbitrary}\textup{(ii)}
are independent of the exponent.
\end{proof}

\smallskip
\noindent\textbf{Strict inclusions.}
We construct a trace whose admissible exponents have a prescribed lower
endpoint by changing the dimension of a regular Cantor set.

A compact set $E\subset\R$ of positive diameter is $s$-regular if it
supports a probability measure $\mu$ with $\mu(B(x,r))\asymp r^s$ for
$x\in E$ and $0<r\le\operatorname{diam} E$. For $0<\lambda<1$ we use
$\mathcal R_\lambda(f,g)$ for the bilinear form with kernel $|x-y|^{-\lambda}$,
and write $\mathcal R_\lambda(f)=\mathcal R_\lambda(f,f)$.

\begin{lemma}\label{disk:power-whitney}
Let $0<s<\lambda<1$ and let $E\subset\mathbb R$ be a compact $s$-regular set of positive diameter. Suppose the intervals $Q$ cover $\mathbb R\setminus E$ up to endpoints, have disjoint interiors and satisfy
$a|Q|\le\operatorname{dist}(Q,E)\le b|Q|$ with fixed $a,b>0$. Then, with uniform constants for this family, every nonnegative $f\in L^{2/(2-\lambda)}$ satisfies
$
 \mathcal R_\lambda(f)\asymp\sum_Q\mathcal R_\lambda(f{\bf1}_Q).
$
\end{lemma}
\begin{proof}
Write $\delta=\operatorname{dist}(\,\cdot\,,E)$, $\sigma=(1-\lambda)/2$,
$f_Q=f{\bf1}_Q$, $m_Q=\int_Q f$, and $g=\sum_Q (m_Q/|Q|){\bf1}_Q$.
Let $I_\sigma$ denote convolution with $|x|^{\sigma-1}$. Apply
\cite[Theorem~4.1]{DILTV} in dimension one with potential order $\sigma$,
$p=q=2$, and input weight exponent $2\sigma$. The output weight exponent
is $(1-2\sigma+2\sigma)-1=0$. The lower Assouad codimension of $E$ is
$1-s$, so the required bound $1-s>2\sigma=1-\lambda$ follows from
$s<\lambda$. The resulting estimate and the convolution identity for
Riesz kernels give
\[
 \mathcal R_\lambda(g)=c_\sigma\|I_\sigma g\|_2^2
 \lesssim\int g^2\delta^{2\sigma}
 \asymp\sum_Q m_Q^2|Q|^{-\lambda}
 \le\sum_Q\mathcal R_\lambda(f_Q).
\]
If $\operatorname{dist}(Q,J)\ge(a/2)\max\{|Q|,|J|\}$, the kernel
varies by a bounded factor on $Q\times J$. The sum of these interactions
is therefore $O(\mathcal R_\lambda(g))$. For the remaining pairs with
$|Q|\ge|J|$, the Whitney bounds give
$a|Q|\le\operatorname{dist}(Q,J)+(b+1)|J|$, so $|J|\asymp|Q|$.
Disjoint interiors give boundedly many such neighbors per interval.
Cauchy--Schwarz for the positive Riesz form controls their total by
$C\sum_Q\mathcal R_\lambda(f_Q)$. Finite restriction and monotone
convergence give the upper estimate, since $E$ has measure zero.
Positivity gives the reverse estimate.
\end{proof}

Fix $0<s<1$ and $0<\gamma<1-s$. Starting with $[0,1]$, retain at
each step the two end intervals of relative length $2^{-1/s}$ in each
remaining interval. Let $E$ be the resulting Cantor set. On $\R$ put
\[
 w(x)=1+\operatorname{dist}(x,E)^{-\gamma},
 \qquad h(x)=\int_0^x w(y)\,dy.
\]

\begin{theorem}\label{disk:power-strict}
The circle homeomorphism induced by $h$ is strongly quasisymmetric.
For $0<\lambda<1$, its quasiconformal extensions preserve $K_\lambda$
multiplier interpolation in both directions if and only if $\lambda>s'$,
where $s'=s/(1-\gamma)$.
\end{theorem}
\begin{proof}
The probability measure assigning mass $2^{-n}$ to each generation-$n$
interval is $s$-regular by comparison of balls with basic intervals.
Write $\delta=\operatorname{dist}(\,\cdot\,,E)$. Since $\gamma<1-s$,
the distance-weight theorem \cite[Theorem~3.4(A) and (12)]{DILTV} gives
$\delta^{-\gamma}\in A_1$ and $\int_I\delta^{-\gamma}\lesssim
|I|^{1-\gamma}$ for intervals $I$ meeting $E$. Here $A_1$ consists of
weights whose interval averages are bounded by a fixed multiple of their
essential infima on the same intervals. Thus $w\in A_1\subset
A_\infty$ and $h$ is strongly quasisymmetric on the line. Its circle representative is
quasisymmetric by \cite{BA} and strongly quasisymmetric by
Lemma~\ref{disk:cayley-strong}. For $x,y\in E$,
the reverse integral bound follows from $\delta\le|x-y|$ between them.
As $|x-y|\le1$, we get $|h(x)-h(y)|\asymp|x-y|^{1-\gamma}$.
The pushforward of the regular measure is therefore $s'$-regular on $h(E)$.

Take maximal dyadic intervals $Q$ for which $3Q\cap E=\varnothing$.
The parent interval fails this condition, so $\operatorname{dist}(Q,E)
\asymp|Q|$. Quasisymmetry gives $\operatorname{dist}(h(Q),h(E))
\asymp |h(Q)|$, since each gap from $Q$ to $E$ has length at least a fixed
multiple of $|Q|$, and some gap has length at most a fixed multiple.
On $Q$ we have $w\asymp m_Q=1+|Q|^{-\gamma}$ and
$|h(x)-h(y)|\asymp m_Q|x-y|$.

Fix $s'<\beta<1$, set $p_\beta=2/(2-\beta)$, and let $U_h$ use this
exponent. With $f_Q=f{\bf1}_Q$, a change of variables gives
\[
 \mathcal R_\beta(U_h f_Q)
 =\iint_{Q^2}\frac{f(x)f(y)(w(x)w(y))^{\beta/2}}
 {|h(x)-h(y)|^\beta}\,dx\,dy
 \asymp \mathcal R_\beta(f_Q).
\]
The constants are uniform in $Q$ because the powers of $m_Q$ cancel. Lemma~\ref{disk:power-whitney} applies both to $E$ and to $h(E)$, since $s,s'<\beta$. Summing the local estimates yields $\mathcal R_\beta(U_h f)\asymp\mathcal R_\beta(f)$ for every nonnegative $f\in L^{p_\beta}$. Theorem~\ref{disk:power-functions} gives preservation for $K_\beta$.

At the critical exponent put $r=2^{-1/s}$ and
$r'=r^{1-\gamma}=2^{-1/s'}$. Let $\mathcal I_n$ be the $2^n$
generation-$n$ intervals. Each has length $r^n$ and image length
comparable to $(r')^n$, since its endpoints belong to $E$.
For each fixed $I\in\mathcal I_n$, exactly $2^{k-1}$ intervals $J$
have smallest common ancestor with $I$ at generation $n-k$
($1\le k\le n$). The middle gap of that ancestor gives
$|I\vee J|\asymp r^{n-k}$, and the endpoint estimate on $E$ gives
$|h(I)\vee h(J)|\asymp (r')^{n-k}$.
By \eqref{disk:interval-energy}, the corresponding row sums satisfy
\[
 \sum_{J\in\mathcal I_n}\Xi_{s'}(I,J)
 \asymp 1+\sum_{k=1}^n 2^{k-1}r^{ks'}\asymp 1,\qquad
 \sum_{J\in\mathcal I_n}\Xi_{s'}(h(I),h(J))
 \asymp 1+\sum_{k=1}^n 2^{k-1}(r')^{ks'}\asymp n.
\]
Here $2r^{s'}<1$ and $2(r')^{s'}=1$. Summing the rows shows that for
unit weights the ratio of the image energy to the original energy
grows like $n$. Theorem~\ref{disk:power-energy} excludes $s'$ and
Theorem~\ref{disk:power-monotone} then excludes every $\lambda<s'$.
\end{proof}

Given $0<\alpha<\beta<1$, choose $0<s<\alpha<s'<\beta$ and
$\gamma=1-s/s'$. Theorem~\ref{disk:power-strict} gives a trace
admissible for $\beta$ and excluded for $\alpha$. Each power trace
class is contained in the Hardy trace class by
Theorems~\ref{disk:power-strong} and~\ref{thm:hardy}.

\subsection{The Dirichlet space}

Equip the Dirichlet space with the normalized kernel
$D_0(z,w)=\sum_{n\ge0}(z\bar w)^n/(n+1)$. For distinct
$\xi,\eta\in\mathbb T$, put $\tau(\xi,\eta)=1+\log(2/|\xi-\eta|)$,
and set $\tau(\xi,\xi)=\infty$.

A circle homeomorphism $h$ satisfies the \emph{logarithmic three-point
condition} if, for every sequence of triples $(\xi_n,\eta_n,\zeta_n)$
with $0<|\xi_n-\eta_n|\to0$ and $0<|\xi_n-\zeta_n|\to0$,
\begin{equation}\label{disk:log-triples}
 \tau(\xi_n,\eta_n)\sim\tau(\xi_n,\zeta_n)
 \quad\Longleftrightarrow\quad
 \tau(h\xi_n,h\eta_n)\sim\tau(h\xi_n,h\zeta_n).
\end{equation}

\begin{theorem}\label{disk:dirichlet}
A circle homeomorphism \(h\) occurs as the trace of a Dirichlet
preserver if and only if it satisfies the logarithmic three-point
condition \eqref{disk:log-triples}. This condition implies
that $h$ and $h^{-1}$ are H\"older continuous. The arc extension
$S_h$ of every such $h$ is a homeomorphic preserver.
\end{theorem}
\begin{proof}
Put $t(z)=\log(e/(1-|z|^2))$ and $r_s=(1-e^{1-s})^{1/2}$, so that
$t(r_s\xi)=s$ for $s\ge1$. The coefficients of
$D_0(z,w)-(1-\log(1-z\bar w))$ are absolutely summable.
Since the logarithm has bounded imaginary part,
$D_0(z,w)=1-\log|1-z\bar w|+O(1)$ with uniformly bounded complex
error. By \eqref{ball:den} in dimension one,
\begin{equation}\label{disk:log-min}
 D_0(r_s\xi,r_u\eta)=\min\{s,u,\tau(\xi,\eta)\}+O(1).
\end{equation}
With the chord metric and $e_j=e^{-2-j}$, $\tau(\xi,\eta)$ differs
from $1+N_e(|\xi-\eta|)$ by $O(1)$ uniformly off the diagonal.
The positive log-convex coefficients of $D_0$ give an irreducible
complete Pick kernel by \cite[Lemma~2.3 and Remark~7.1(ii)]{HartzIso},
so \textup{(SC)} holds by \cite[Theorem~1.1]{AHMR}.
Thus Theorem~\ref{inv:ray} applies.

Let $\Phi$ be a preserver with trace $h$ and write
$b_\xi(s)=t(\Phi(r_s\xi))$.
For $s,u\to\infty$, uniformly for varying rays,
\[
 s\sim u \quad\Longleftrightarrow\quad b_\xi(s)\sim b_\xi(u).
\]
The forward implication is \eqref{inv:radial-depth}. For the converse
use \eqref{inv:two-radii} on the same ray, where
$\tau(h\xi,h\xi)=\infty$. Now take $s=\tau(\xi,\eta)$ and
$u=\tau(\xi,\zeta)$. By \eqref{inv:recover},
$b_\xi(s)\sim\tau(h\xi,h\eta)$ and $b_\xi(u)\sim\tau(h\xi,h\zeta)$,
which proves \eqref{disk:log-triples}.

Conversely, assume \eqref{disk:log-triples}. For a closed arc $I\subset\mathbb T$ with $|I|>0$, put
$L(I)=1+\log(1/|I|)$, and set $L(\mathbb T)=1$.
For a sufficiently short arc $I$ and $x\in I$, let $a$ be the
endpoint farther from $x$ in arc length and $b$ the other endpoint.
As $|I|\to0$, both $\tau(a,x)$ and $\tau(a,b)$ equal $L(I)+O(1)$.
The triple condition at $a$ gives $\tau(hx,ha)\sim L(h(I))$, uniformly
in $x$ (immediately if $x=b$). For nested arcs $I\subseteq J$ with
$|J|\to0$, compare their far endpoints from the same $x\in I$. Applying
\eqref{disk:log-triples} at $x$ gives
\begin{equation}\label{disk:reference-depths}
 L(I)\sim L(J)\quad\Longleftrightarrow\quad L(h(I))\sim L(h(J)).
\end{equation}

Divide $I$ into $n=\lceil |I|^{-1}\rceil$ equal subarcs $J$.
Since $L(J)=L(I)+\log n$, we have $L(J)/L(I)\to2$ as $|I|\to0$.
We claim that $L(h(J))\ge(1+c)L(h(I))$ for some $c>0$ and every child
of every sufficiently short $I$. Otherwise, since $h(J)\subseteq h(I)$,
there would be arcs $I_k$ with $|I_k|\to0$ and children $J_k$ such that
$1\le L(h(J_k))/L(h(I_k))<1+1/k$. The reverse implication in
\eqref{disk:reference-depths} would then give $L(J_k)/L(I_k)\to1$,
contrary to the limit above.
Thus $|h(J)|\le |h(I)|^{1+c}$ and summation gives $|h(I)|^{-c}\le n$.
This yields $L(h(I))\lesssim L(I)$. Applying the argument to $h^{-1}$
gives $L(h(I))\asymp L(I)$, first for short arcs and then for all arcs
by compactness. In particular $h$ is bi-H\"older.

For $I=I_z$ and $J=I_w$ take $I_0=\mathbb T$, and let $K=I\vee J$
be any shortest closed arc containing $I\cup J$. For nonzero nodes,
$|K|$ is comparable to the maximum of $|I|,|J|$ and the chord between
their centers. Thus \eqref{disk:log-min} gives $D_0(z,w)=L(K)+O(1)$,
also for a zero node. The representation
$D_0(z,w)=\int_0^1(1-uz\bar w)^{-1}\,du$ gives $\Rea D_0\ge1/2$.
It follows that
\[
 \Rea\Gamma_{D_0}(z,w)\asymp L(K)/\sqrt{L(I)L(J)}.
\]
Let $K'=h(I)\vee h(J)$. By minimality, $|K'|\le |h(K)|$ and
$|K|\le |h^{-1}(K')|$. The two-sided depth bound gives $L(K')\asymp L(K)$,
so $I_{S_hz}=h(I_z)$ and Proposition~\ref{prop:energy} yield the
projection comparison.

On escaping pairs \eqref{disk:log-min} gives the sharper equivalence
$d_{D_0}(z,w)\to0$ exactly when $L(I)\sim L(K)\sim L(J)$. In this case
$|K|\to0$ and eventually $|h(K)|<1/2$. Its two endpoints belong to
$h(I)\cup h(J)$, so $K'=h(K)$. Apply \eqref{disk:reference-depths} to
$I,J\subseteq K$ and repeat with $h^{-1}$ to obtain the two directions
of the small-distance condition. The arc extension preserves and
reflects escape, so Corollary~\ref{thm:preserver} gives preservation.
\end{proof}

\begin{proof}[Proof of Theorem~\ref{classical:factorization} for the Dirichlet space]
We have
\[
 1-\log|1-z\bar w|
 =\frac{t(z)+t(w)}2-\log\cosh(\beta(z,w)/2),\qquad
 |t(z)-t(w)|\le\beta(z,w).
\]
The inequality follows from $t(z)=1+2\log\cosh(\beta(0,z)/2)$.
For $t(z)\to\infty$, \eqref{disk:log-min} shows that
$d_{D_0}(z,w)\to0$ forces $t(w)/t(z)\to1$. When the depths have ratio tending to one, the displayed identity and the bounded
complex error in $D_0(z,w)=1-\log|1-z\bar w|+O(1)$ give
$d_{D_0}(z,w)\to0$ exactly when $\beta(z,w)=o(t(z))$.
The latter bound itself forces $t(w)/t(z)\to1$ by the displayed
inequality. Since $1,z\in\HH(D_0)$, the relation $\sim_{D_0}$ is
equality. Corollary~\ref{inv:identity} therefore gives the
identity-trace characterization in Theorem~\ref{classical:factorization}.
For every Dirichlet trace $h$ we have proved that its arc extension
$S_h$ is a preserver. Equation~\eqref{eq:trace-factor} gives the unique factorization.
Since $S_{g\circ h}=S_g\circ S_h$, the map $h\mapsto S_h$ is a
homomorphic section of the trace map on bijective preservers.
\end{proof}

Define $G(0)=0$ and $G(r_s\xi)=r_{s+\sqrt{s}-1}\xi$ for $s>1$ and
$\xi\in\mathbb T$. Since $s\mapsto s+\sqrt{s}-1$ is an increasing
homeomorphism of $[1,\infty)$, $G$ is a radial homeomorphism with
identity trace. Its hyperbolic displacement satisfies
$\beta(G(r_s\xi),r_s\xi)=\sqrt{s}+O(1)=o(s)$ as $s\to\infty$.
Thus $G$ is a Dirichlet preserver by Theorem~\ref{classical:factorization}.
Its unbounded displacement excludes it from the Hardy identity-trace class.

A bi-H\"older circle homeomorphism can fail the logarithmic three-point
condition. In a local angular coordinate, set $h(x)=x$ for small $x\ge0$
and $h(x)=-x^2$ for small $x\le0$, and extend $h$ affinely across the
complementary arc. Then $h$ is Lipschitz and $h^{-1}$ is $1/2$-H\"older.
For the triple with angular coordinates $0,x,-x$, the two $\tau$-values
based at $0$ are equal. After applying $h$, the corresponding values are
$\log(1/x)+O(1)$ and $2\log(1/x)+O(1)$ as $x\downarrow0$.
Their ratio tends to $1/2$, so \eqref{disk:log-triples} fails.

\subsection*{Comparison on the disk}

For $K_t(z,w)=(1-z\bar w)^{-t}$ write $\mathcal P_t$ and $\mathcal B_t$
for its preserver and trace classes, with $\mathcal P_H=\mathcal P_1$
and $\mathcal B_H=\mathcal B_1$. Use $\mathcal P_{\mathcal D}$ and
$\mathcal B_{\mathcal D}$ for Dirichlet. On the circle,
$\mathrm{QS}(\mathbb T)$ denotes the quasisymmetric homeomorphisms and
$\mathcal{BH}(\mathbb T)$ the homeomorphisms that are H\"older in both
directions.

\begin{theorem}\label{disk:trace-geometry}\label{disk:plateau}
For $t\ge1$, the multiplier algebra of $\HH(K_t)$ is
isometrically $H^\infty(\D)$, and
$I_{K_t}(\Lambda)=I_{K_1}(\Lambda)$ for every indexed family.
For $0<\alpha<\gamma<1\le t$,
\[
 \mathcal P_\alpha\subsetneq\mathcal P_\gamma
 \subsetneq\mathcal P_1=\mathcal P_t
 \subsetneq\mathcal P_{\mathcal D},\qquad
 \mathcal B_\alpha\subsetneq\mathcal B_\gamma
 \subsetneq\mathcal B_1=\mathcal B_t
 \subsetneq\mathcal B_{\mathcal D}.
\]
Moreover,
$\mathrm{QS}(\mathbb T)\subsetneq\mathcal B_{\mathcal D}\subsetneq\mathcal{BH}(\mathbb T)$.
\end{theorem}
\begin{proof}
For $t>1$, the factorization $K_t=K_1K_{t-1}$ with $K_{t-1}$
positive definite shows that every contractive Hardy multiplier is
contractive on $\HH(K_t)$, by the positive kernel multiplier test.
Conversely, every contractive multiplier of $\HH(K_t)$ is analytic
since $1\in\HH(K_t)$, and evaluation on kernel vectors bounds its
modulus by one. Thus the multiplier unit ball is the unit ball of
$H^\infty(\D)$ for every $t\ge1$. The interpolation constants agree
for every indexed family, so $\mathcal P_t=\mathcal P_1$ and
$\mathcal B_t=\mathcal B_1$.

Theorems~\ref{disk:power-monotone}, \ref{disk:power-strong},
and~\ref{thm:hardy} give
$\mathcal B_\alpha\subseteq\mathcal B_\gamma\subseteq\mathcal B_1$.
Both inclusions are strict by Theorem~\ref{disk:power-strict}:
choose its threshold $s'$ in $(\alpha,\gamma)$ for the first
inclusion and in $(\gamma,1)$ for the second.

Let $h\in\mathrm{QS}(\mathbb T)$. For two short chords from a common
point, write $a,b$ for their lengths and $a',b'$ for their image
lengths. Power quasisymmetry gives
$|\log(a'/b')|\lesssim_h 1+|\log(a/b)|$, and the two-sided
H\"older estimate gives $\log(2/b')\asymp_h\log(2/b)$
\cite[Corollary~3.12 and Theorem~3.14]{TV}.
If the original $\tau$-values have ratio tending to one, then
$|\log(a/b)|=o(\log(2/b))$. The two estimates yield
$|\log(a'/b')|=o(\log(2/b'))$, so the image $\tau$-values also
have ratio tending to one. Applying the same argument to $h^{-1}$
proves \eqref{disk:log-triples}. Hence
$\mathrm{QS}(\mathbb T)\subseteq\mathcal B_{\mathcal D}$.

To see that this inclusion is strict, use an angular coordinate and
set $h(t)=t$ on $[-\delta,0]$ and $h(t)=t\log(e/t)$ on $(0,\delta]$
for sufficiently small $\delta>0$. Extend $h$ affinely across the
complementary arc. The images of $[-u,0]$ and $[0,u]$ have length
ratio $|h([0,u])|/|h([-u,0])|=\log(e/u)$, so $h$ is not
quasisymmetric. For every sufficiently short arc of length $u$, its
image length $u'$ satisfies $cu\le u'\le Cu\log(e/u)$. Indeed,
$h'$ is bounded below by a positive constant and is bounded above
off $(0,\delta)$. On $(0,\delta)$ the derivative $\log(1/t)$ is
decreasing, so its integral over any interval of length at most $u$
is at most $\int_0^u\log(1/t)\,dt=u\log(e/u)$.
Since short arc lengths are comparable to their chord lengths,
these bounds give $\tau(h\xi,h\eta)/\tau(\xi,\eta)\to1$ uniformly
as $|\xi-\eta|\to0$. Thus $h$ satisfies \eqref{disk:log-triples}
and belongs to $\mathcal B_{\mathcal D}$. Since every Hardy trace
is quasisymmetric, this also proves
$\mathcal B_1\subsetneq\mathcal B_{\mathcal D}$.
The bi-H\"older conclusion of Theorem~\ref{disk:dirichlet} and the
quadratic example following its proof give
$\mathcal B_{\mathcal D}\subsetneq\mathcal{BH}(\mathbb T)$.

Finally, Theorem~\ref{classical:factorization} gives the same
identity-trace class for the power and Hardy kernels. Every map in
this class has bounded hyperbolic displacement, so it satisfies
\eqref{disk:dirichlet-id} and takes compact subdisks into relatively
compact subsets of $\D$. It therefore belongs to the Dirichlet
identity-trace class. Since all three disk models use the same arc
extension $S_h$, the factorization $\Phi=\Psi\circ S_h$ gives the
corresponding inclusions of preserver classes. Each inclusion is
strict: for a trace $h$ in the larger trace class but outside the
smaller one, $S_h$ belongs only to the larger of the two preserver
classes.
\end{proof}

\subsection{The Drury--Arveson space}\label{ball:DA}

Let $K(z,w)=(1-\ip zw)^{-1}$ on $\mathbb B_d$, where $2\le d<\infty$.
On $S=\partial\mathbb B_d$ use the normalized Kor\'anyi distance
$D(\xi,\eta)=(|1-\ip{\xi}{\eta}|/2)^{1/2}$, and let $\beta$ be
the hyperbolic distance in \eqref{ball:distance}.
By Theorem~\ref{ball:coefficients}\textup{(A)}, every preserver is a
quasiisometry and its trace is quasisymmetric for $D$. We characterize
which such homeomorphisms occur as traces.

A pair $p=(\xi,u)\in S\times(0,1]$ represents the point
$z_p=\sqrt{1-u^2}\,\xi$. At height $u=1$, every direction $\xi\in S$
represents the origin and is allowed in the energy test below.
For $p'=(\eta,v)$, put
\begin{equation}\label{ball:W}
 W(p,p')=
 \frac{uv\bigl(u^2+v^2+\|\xi-\eta\|^2\bigr)}
      {\bigl(u^2+v^2+D(\xi,\eta)^2\bigr)^2}.
\end{equation}
For a finite list $\mathbf p=(p_i)_{i=1}^n$ and nonnegative weights
$\mathbf c=(c_i)_{i=1}^n$, define
$E(\mathbf p;\mathbf c)=\sum_{i,j=1}^n c_i c_j W(p_i,p_j)$.

For a homeomorphism $h:S\to S$, set $R_u\xi=e^{iu^2}\xi$ and
$a_h(\xi,u)=D(h\xi,h(R_u\xi))$ for $0<u\le1$. Set
$H_h(\xi,u)=(h\xi,a_h(\xi,u))$ for $0<u<1$ and
$H_h(\xi,1)=(h\xi,1)$, so that every representation of the origin
is sent to a representation of the origin. For a finite list, write
$H_h\mathbf p=(H_h(p_i))_{i=1}^n$.

For $T:\mathbb B_d\to\mathbb B_d$, we shall use the condition
\begin{equation}\label{ball:pair}
 \beta(z_n,w_n)\to0
 \quad\Longleftrightarrow\quad
 \beta(Tz_n,Tw_n)\to0
\end{equation}
for all sequences $(z_n)$ and $(w_n)$ with $\|z_n\|,\|w_n\|\to1$.

\begin{theorem}\label{ball:sphere}
Let $2\le d<\infty$. A homeomorphism $h:S\to S$ is the trace of a
map preserving multiplier interpolation for the Drury--Arveson space in both directions if and only if $h$
is quasisymmetric for $D$ and there exists $C\ge1$ such that
\begin{equation}\label{ball:energy}
 C^{-1}E(\mathbf p;\mathbf c)\le
 E(H_h\mathbf p;\mathbf c)\le C E(\mathbf p;\mathbf c)
\end{equation}
for every finite list $\mathbf p$ and every choice of nonnegative
weights $\mathbf c$. Each such $h$ has a homeomorphic preserver as
an extension. Two preservers $\Phi,\Psi$ have the same trace if and
only if $\sup_{z\in\mathbb B_d}\beta(\Phi z,\Psi z)<\infty$.
\end{theorem}

\begin{proof}
Write $z=z_p=r\xi$ and $w=z_{p'}=s\eta$. We first show that
\begin{equation}\label{ball:real}
 \Rea\Gamma_K(z_p,z_{p'})\asymp W(p,p').
\end{equation}
Indeed, $\Rea\Gamma_K(z,w)=uv\,\Rea(1-\ip zw)/|1-\ip zw|^2$, and
$\Rea(1-\ip zw)=1-rs+\tfrac12rs\|\xi-\eta\|^2$.
Since $1-rs\asymp u^2+v^2$, the latter expression is comparable to
$u^2+v^2+\|\xi-\eta\|^2$. For $rs\ge1/2$ this follows directly,
and for $rs<1/2$ it follows from $\|\xi-\eta\|^2\le4$.
Equation~\eqref{ball:den} now gives \eqref{ball:real}.
By \eqref{ball:W}, replacing either height by a comparable height
changes $W$ by at most a fixed factor.

Fix a homeomorphism $h:S\to S$ quasisymmetric for $D$, and write
$a=a_h$. We construct an extension of $h$ whose height on the ray
through $\xi$ is comparable to $a(\xi,u)$ and strictly increasing in $u$.
Since $D(\xi,R_u\xi)\asymp u$, quasisymmetry gives
$c\le a(\xi,\lambda u)/a(\xi,u)\le1/2$ uniformly in $\xi,u$ for
some fixed $\lambda\in(0,1)$ and $c>0$. Choose $u_0\in(0,1)$ with
$\max_\xi a(\xi,u_0)<1/2$. Set $b(\xi,1)=1$ and
$b(\xi,t)=a(\xi,t)$ at the heights $t=u_0\lambda^k$, $k\ge0$.
Between consecutive heights interpolate $\log b$ linearly in $\log u$.

The slopes lie in a fixed interval $[m,M]\subset(0,\infty)$ by the
ratio bounds above and, on $[u_0,1]$, by compactness. Quasisymmetry
gives $b\asymp a$ between consecutive heights below $u_0$, and
compactness gives the same comparison on $[u_0,1]$. Thus $b$ is
continuous, is strictly increasing in $u$ on each ray, and tends
uniformly to zero as $u\to0$. It follows that
$S_h(z_p)=\sqrt{1-b(\xi,u)^2}\,h(\xi)$ extends to a homeomorphism
of the closed ball with trace $h$.

We next verify \eqref{ball:pair}. For $u,v\to0$, we have
\begin{equation}\label{ball:small}
 \beta(z,w)\to0
 \quad\Longleftrightarrow\quad
 u/v\to1 \quad\text{and}\quad D(\xi,\eta)=o(u).
\end{equation}
To see this, write $(1-\ip zw)/(uv)=A+B$, where
$A=(1-rs)/(uv)\ge1$ and $B=rs(1-\ip{\xi}{\eta})/(uv)$.
Since $\Rea B\ge0$, we have $|A+B|\to1$ exactly when $A\to1$
and $B\to0$. The identity $A=(u/v+v/u-uv)/(1+rs)$ shows that
$A\to1$ is equivalent to $u/v\to1$. Under this condition,
$|B|=2rsD(\xi,\eta)^2/(uv)$ tends to zero exactly when
$D(\xi,\eta)=o(u)$. Equation~\eqref{ball:distance} gives
\eqref{ball:small}.

Comparing $\eta$ with $R_u\xi$ at $\xi$ and using $b\asymp a$,
quasisymmetry of $h$ and $h^{-1}$ gives
$D(\xi,\eta)=o(u)$ if and only if $D(h\xi,h\eta)=o(b(\xi,u))$.
Under this angular condition, $b(\eta,u)/b(\xi,u)\to1$.
Indeed, let $t$ be either of the two interpolation heights bracketing
$u$. Then $t\asymp u$ and
$D(R_t\xi,R_t\eta)=D(\xi,\eta)=o(t)$. Applying quasisymmetry at
$\xi$ and at $R_t\xi$ gives
$D(h\xi,h\eta)+D(h(R_t\xi),h(R_t\eta))=o(a(\xi,t))$.
The triangle inequality yields $a(\eta,t)/a(\xi,t)\to1$ at both
heights, so logarithmic interpolation gives the claim at $u$.

The slope bounds give
$m|\log(v/u)|\le|\log(b(\eta,v)/b(\eta,u))|\le M|\log(v/u)|$.
Consequently, under the angular condition, $u/v\to1$ if and only
if $b(\xi,u)/b(\eta,v)\to1$. Applying \eqref{ball:small} to the
points and their images proves \eqref{ball:pair}. Since $S_h$ also
preserves and reflects escape, Theorem~\ref{thm:coarse} makes it a
quasiisometry.

The pair $(h\xi,b(\xi,u))$ represents $S_h(z_p)$. Its height is
comparable to that of $H_h(p)$ for $u<1$, since $b\asymp a_h$,
and both heights equal one for $u=1$. Thus \eqref{ball:real} and
the height comparison for $W$ show that condition
\eqref{ball:energy} is equivalent to the two-sided comparison of
the real-part energies for $S_h$. Since $S_h$ is injective and
satisfies \eqref{ball:pair}, Proposition~\ref{prop:energy} and
Corollary~\ref{thm:preserver} show that $S_h$ is a preserver if
and only if \eqref{ball:energy} holds.

If a preserver $\Phi$ has trace $h$, then $\Phi$ and $S_h$ are
quasiisometries with the same trace and hence are at bounded distance
by \cite[Fact~1.4(b)]{BH}. Both satisfy \eqref{ball:pair}, so
Lemma~\ref{lem:hardy-displacement} implies that $S_h$ is a preserver.
This proves necessity. Conversely, when \eqref{ball:energy} holds
for a quasisymmetric $h$, the map $S_h$ is the required homeomorphic
preserver. The same cited fact gives the equivalence between equal
traces and bounded distance for any two preservers.
\end{proof}

\begin{proof}[Proof of Theorem~\ref{classical:factorization} for the Drury--Arveson space]
Theorem~\ref{ball:sphere} supplies a homeomorphic preserver $S_h$ for
each realizable trace $h$. Its inverse extends $h^{-1}$, so
\eqref{eq:trace-factor} gives the unique factorization. A preserver
with identity trace satisfies \eqref{ball:pair} by
Corollary~\ref{thm:preserver} and is at bounded distance from the
identity by Theorem~\ref{ball:sphere}. Conversely, for any injection
with these two properties, Lemma~\ref{lem:hardy-displacement} transfers
preservation from the identity, and bounded distance gives identity
trace. This proves the remaining characterization of $\mathcal I(K)$.
\end{proof}
\section*{Data availability}

No research data were generated or analyzed in this study.

\section*{Funding}

This research received no specific grant from any
funding agency.

\section*{Declaration of competing interest}

The author declares no competing interests.
\section*{Declaration of AI use}
The author used generative AI tools to assist with developing and checking mathematical arguments, identifying relevant literature, and drafting the manuscript.
The author has verified the mathematical arguments and takes full responsibility for the results and the final content of the paper.


\begin{thebibliography}{99}

\bibitem{AM}
J.~Agler and J.~E.~McCarthy,
\href{https://doi.org/10.1006/jfan.2000.3599}{Complete Nevanlinna--Pick kernels},
\emph{J. Funct. Anal.} \textbf{175} (2000), no.~1, 111--124.

\bibitem{AHMR}
A.~Aleman, M.~Hartz, J.~E.~McCarthy, and S.~Richter,
\href{https://doi.org/10.1093/imrn/rnx237}{Interpolating sequences in spaces with the complete Pick property},
\emph{Int. Math. Res. Not. IMRN} \textbf{2019} (2019), no.~12, 3832--3854.

\bibitem{ABP}
N.~Arcozzi, D.~Blasi, and J.~Pau,
\href{https://doi.org/10.1512/iumj.2009.58.3589}{Interpolating sequences on analytic Besov type spaces},
\emph{Indiana Univ. Math. J.} \textbf{58} (2009), no.~3, 1281--1318.
\href{https://doi.org/10.1512/iumj.2010.59.4724}{Corrigendum},
\emph{ibid.} \textbf{59} (2010), no.~6, 1931--1934.

\bibitem{ARSDA}
N.~Arcozzi, R.~Rochberg, and E.~Sawyer,
\href{https://doi.org/10.1016/j.aim.2008.03.001}{Carleson measures for the Drury--Arveson Hardy space and other Besov--Sobolev spaces on complex balls},
\emph{Adv. Math.} \textbf{218} (2008), no.~4, 1107--1180.

\bibitem{ARSWDistance}
N.~Arcozzi, R.~Rochberg, E.~T.~Sawyer, and B.~D.~Wick,
\href{https://doi.org/10.1090/conm/547/10805}{Distance functions for reproducing kernel Hilbert spaces},
in \emph{Function Spaces in Modern Analysis},
Contemporary Mathematics, vol.~547,
American Mathematical Society, Providence, RI, 2011, pp.~25--53.

\bibitem{AZ}
K.~Astala and M.~Zinsmeister,
\href{https://doi.org/10.1007/BF01446592}{Teichm\"uller spaces and BMOA},
\emph{Math. Ann.} \textbf{289} (1991), 613--625.

\bibitem{BaloghBonk}
Z.~M.~Balogh and M.~Bonk,
\href{https://doi.org/10.1007/S000140050138}
{Gromov hyperbolicity and the Kobayashi metric on strictly pseudoconvex domains},
\emph{Comment. Math. Helv.} \textbf{75} (2000), no.~3, 504--533.

\bibitem{BH}
Y.~Benoist and D.~Hulin,
\href{https://doi.org/10.4007/annals.2017.185.3.4}{Harmonic quasi-isometric maps between rank one symmetric spaces},
\emph{Ann. of Math.} (2) \textbf{185} (2017), no.~3, 895--917.

\bibitem{BA}
A.~Beurling and L.~Ahlfors,
\href{https://doi.org/10.1007/BF02392360}{The boundary correspondence under quasiconformal mappings},
\emph{Acta Math.} \textbf{96} (1956), 125--142.

\bibitem{BCMS}
M.~Bownik, P.~Casazza, A.~W.~Marcus, and D.~Speegle,
\href{https://doi.org/10.1515/crelle-2016-0032}{Improved bounds in Weaver and Feichtinger conjectures},
\emph{J. Reine Angew. Math.} \textbf{749} (2019), 267--293.

\bibitem{Carleson}
L.~Carleson,
\href{https://doi.org/10.2307/2372840}{An interpolation problem for bounded analytic functions},
\emph{Amer. J. Math.} \textbf{80} (1958), no.~4, 921--930.

\bibitem{CFT}
I.~Chalendar, E.~Fricain, and D.~Timotin,
\href{https://doi.org/10.48550/arXiv.1106.3408}{A short note on the Feichtinger conjecture},
preprint (2011), \href{https://arxiv.org/abs/1106.3408}{\mbox{arXiv:1106.3408}}.

\bibitem{CFT2003}
I.~Chalendar, E.~Fricain, and D.~Timotin,
\href{https://doi.org/10.5802/aif.1987}
{Functional models and asymptotically orthonormal sequences},
\emph{Ann. Inst. Fourier (Grenoble)} \textbf{53} (2003), no.~5,
1527--1549.

\bibitem{CDH}
N.~Chalmoukis, A.~Dayan, and M.~Hartz,
\href{https://doi.org/10.1090/tran/9123}{Simply interpolating sequences in complete Pick spaces},
\emph{Trans. Amer. Math. Soc.} \textbf{377} (2024), no.~5, 3261--3286.

\bibitem{CM}
L.~Chen and K.~Mann,
\href{https://doi.org/10.1215/00127094-2022-0019}{Structure theorems for actions of homeomorphism groups},
\emph{Duke Math. J.} \textbf{172} (2023), no.~5, 915--962.

\bibitem{DILTV}
B.~Dyda, L.~Ihnatsyeva, J.~Lehrb\"ack, H.~Tuominen, and A.~V.~V\"ah\"akangas,
\href{https://doi.org/10.1007/s11118-017-9674-2}{Muckenhoupt $A_p$-properties of distance functions and applications to Hardy--Sobolev-type inequalities},
\emph{Potential Anal.} \textbf{50} (2019), no.~1, 83--105.

\bibitem{FHS}
Y.~Fan, Y.~Hu, and Y.~Shen,
\href{https://doi.org/10.1090/proc/13388}{A note on a BMO map induced by strongly quasisymmetric homeomorphism},
\emph{Proc. Amer. Math. Soc.} \textbf{145} (2017), no.~6, 2505--2512.

\bibitem{Garnett}
J.~B.~Garnett,
\href{https://doi.org/10.1007/0-387-49763-3}{\emph{Bounded Analytic Functions}}, revised first ed.,
Graduate Texts in Mathematics, vol.~236, Springer, New York, 2007.

\bibitem{GN}
M.~J.~Gonz\'alez and A.~Nicolau,
\href{https://www.acadsci.fi/mathematica/Vol23/gonzalez.pdf}{Quasiconformal mappings preserving interpolating sequences},
\emph{Ann. Acad. Sci. Fenn. Math.} \textbf{23} (1998), no.~2, 283--290.

\bibitem{HartzIso}
M.~Hartz,
\href{https://doi.org/10.4153/CJM-2015-050-6}{On the isomorphism problem for multiplier algebras of Nevanlinna--Pick spaces},
\emph{Canad. J. Math.} \textbf{69} (2017), no.~1, 54--106.

\bibitem{HartzCR}
M.~Hartz,
\href{https://doi.org/10.4310/ACTA.2023.v231.n2.a2}{Every complete Pick space satisfies the column-row property},
\emph{Acta Math.} \textbf{231} (2023), no.~2, 345--386.

\bibitem{Hatcher}
A.~Hatcher,
\href{https://pi.math.cornell.edu/~hatcher/AT/ATpage.html}{\emph{Algebraic Topology}}, Cambridge University Press, Cambridge, 2002.

\bibitem{Jones}
P.~W.~Jones,
\href{https://doi.org/10.1007/BF02384312}{Homeomorphisms of the line which preserve BMO},
\emph{Ark. Mat.} \textbf{21} (1983), 229--231.

\bibitem{Kaluza}
Th.~Kaluza,
\href{https://doi.org/10.1007/BF01181155}{\"Uber die Koeffizienten reziproker Potenzreihen},
\emph{Math. Z.} \textbf{28} (1928), 161--170.

\bibitem{Lieb}
E.~H.~Lieb,
\href{https://doi.org/10.2307/2007032}{Sharp constants in the Hardy--Littlewood--Sobolev and related inequalities},
\emph{Ann. of Math.} (2) \textbf{118} (1983), no.~2, 349--374.

\bibitem{MSS}
A.~W.~Marcus, D.~A.~Spielman, and N.~Srivastava,
\href{https://doi.org/10.4007/annals.2015.182.1.8}{Interlacing families II: Mixed characteristic polynomials and the Kadison--Singer problem},
\emph{Ann. of Math.} (2) \textbf{182} (2015), no.~1, 327--350.

\bibitem{TV}
P.~Tukia and J.~V\"ais\"al\"a,
\href{https://doi.org/10.5186/aasfm.1980.0531}{Quasisymmetric embeddings of metric spaces},
\emph{Ann. Acad. Sci. Fenn. Ser. A I Math.} \textbf{5} (1980), no.~1, 97--114.

\bibitem{WuOrbit}
J.~Wu,
\href{https://doi.org/10.48550/arXiv.2608.07259}{Carleson interpolation, boundary rigidity, and classification of spectral transformations preserving diagonal operator orbit frames},
preprint (2026), \href{https://arxiv.org/abs/2608.07259v2}{\mbox{arXiv:2608.07259v2}}.

\bibitem{WuContinuous}
J.~Wu,
\href{https://doi.org/10.48550/arXiv.2609.32891}{Characterizations and boundary regularity of continuous preservers of Carleson interpolating sequences},
preprint (2026), \href{https://arxiv.org/abs/2609.32891}{\mbox{arXiv:2609.32891}}.
\end{thebibliography}
\end{document}